\documentclass[11pt,a4paper]{article}
\usepackage[T1]{fontenc}
\usepackage{lmodern,amsmath,amssymb,amsthm,mathtools,microtype}
\usepackage[margin=25mm,top=25mm,bottom=25mm,headheight=14pt,headsep=8mm]{geometry}
\usepackage{xcolor,fancyhdr,titlesec}
\definecolor{blueink}{HTML}{184E76}
\definecolor{teal}{HTML}{126462}
\definecolor{slate}{HTML}{486074}
\usepackage[colorlinks,linkcolor=blueink,citecolor=teal,urlcolor=teal,
pdftitle={Large deviations of quadratic L-values in the strip and at one under GRH}]{hyperref}
\titleformat{\section}{\large\sffamily\bfseries\color{blueink}}{\thesection}{.7em}{}
\titlespacing*{\section}{0pt}{1.1em}{.55em}
\titleformat{\subsection}{\normalsize\sffamily\bfseries\color{teal}}{\thesubsection}{.7em}{}
\titlespacing*{\subsection}{0pt}{.5em}{.4em}
\newtheoremstyle{result}{5pt}{5pt}{\itshape}{}{\sffamily\bfseries\color{blueink}}{.}{.5em}{}
\theoremstyle{result}
\newtheorem{theorem}{Theorem}
\newtheorem{lemma}{Lemma}
\newtheorem*{conjecture}{Conjecture}
\newcommand{\E}{\mathbb E}
\newcommand{\PP}{\mathbb P}
\newcommand{\av}{\mathbb E_X}
\newcommand{\pr}{\mathbb P_X}
\newcommand{\ind}{\mathbf 1}
\newcommand{\eps}{\varepsilon}
\newcommand{\cG}{\mathcal G}
\newcommand{\cB}{\mathcal B}
\newcommand{\diff}{\,\mathrm d}
\newcommand{\head}[1]{\par\smallskip\noindent{\color{teal}\sffamily\bfseries #1}\enspace}
\DeclareMathOperator{\atanh}{arctanh}
\DeclareMathOperator{\sech}{sech}
\newcommand{\arx}[1]{\href{https://arxiv.org/abs/#1}{arXiv:#1}}
\newcommand{\norm}[1]{\left\|#1\right\|_{\!1}}
\newcommand{\threshold}{\frac{(\log X)^{1-\sigma}}{(\log_2 X)^\sigma}}
\newcommand{\xscale}{(\log X)^{1-\sigma}/(\log_2 X)^\sigma}
\newcommand{\errscale}{(\log X\log_2 X)^\sigma}
\newcommand{\centerlog}{\log\frac{L(\sigma,\chi)}{\sqrt{\zeta(2\sigma)}}}

\hypersetup{linktoc=all,bookmarksopen=true}
\makeatletter
\renewcommand*\l@section{\@dottedtocline{1}{0pt}{2.25em}}
\renewcommand*\l@subsection{\@dottedtocline{2}{2.25em}{2.8em}}
\makeatother
\newcommand{\tocgroup}[1]{%
  \par\addvspace{.40em}%
  \noindent{\sffamily\bfseries\color{teal}#1}\par\nobreak
  \vspace{.14em}}
\newcommand{\groupentry}[1]{\addtocontents{toc}{\protect\tocgroup{#1}}}
\newcounter{authorindex}
\newcounter{emailindex}
\renewcommand{\author}[1]{%
  \stepcounter{authorindex}%
  \expandafter\def\csname byname\arabic{authorindex}\endcsname{#1}}
\newcommand{\address}[2][]{\expandafter\def\csname byaddress#1\endcsname{#2}}
\newcommand{\email}[1]{%
  \stepcounter{emailindex}%
  \expandafter\def\csname bymail\arabic{emailindex}\endcsname{#1}}

\author{Zikang Dong}
\author{Bin Feng}
\author{Ruihua Wang}

\address[Zikang Dong]{School of Mathematical Sciences, Soochow University, Suzhou~215006,~P.~R.~China}
\address[Bin Feng]{School of Mathematics and Big Data, Chongqing University of Education, Chongqing~400065,~P.~R.~China}
\address[Ruihua Wang]{School of Fundamental Sciences, Hainan Bielefeld University of Applied Sciences, Danzhou~578101,~P.~R.~China}

\email{zikangdong@gmail.com}
\email{binfengcq@163.com}
\email{ruih.wan9@gmail.com}

\hypersetup{pdfauthor={Zikang Dong, Bin Feng, Ruihua Wang}}
\newcommand{\byname}[1]{\csname byname#1\endcsname}
\newcommand{\bymail}[1]{\csname bymail#1\endcsname}
\newcommand{\byaddress}[1]{\csname byaddress\byname{#1}\endcsname}
\newcommand{\authorentry}[1]{%
  \parbox[t]{.318\linewidth}{\centering
    {\large\bfseries\byname{#1}\par}\vspace{2pt}%
    {\fontsize{8.7pt}{10.4pt}\selectfont\color{slate}%
     \parbox[t][4\baselineskip][c]{\linewidth}{\centering\byaddress{#1}\par}\par}\vspace{1pt}%
    {\footnotesize\href{mailto:\bymail{#1}}{\texttt{\bymail{#1}}}\par}}}
\begin{document}
\thispagestyle{plain}
\begingroup
\centering
{\LARGE\bfseries\color{blueink} On the distribution of $L(\sigma,\chi_d)$ and $L(\sigma,\chi_p)$\par}
\vspace{10pt}
\noindent\authorentry{1}\hfill\authorentry{2}\hfill\authorentry{3}\par
\endgroup
\vspace{8pt}
\noindent\textbf{Abstract.}
Assuming GRH, we compare both tails of quadratic Dirichlet $L$-values
with their random Euler products. For fixed $1/2<\sigma<1$ we determine
the logarithms of both tails to every fixed order up to a positive multiple
of $(\log X)^{1-\sigma}/(\log_2 X)^\sigma$ for fundamental discriminants
and for prime conductors. In the full family this extends the range of
Lamzouri's unconditional upper-tail estimate by a factor of order
$(\log_2 X/\log_4 X)^{1-\sigma}$.
At $s=1$ the prime conductor comparison reaches
$\tau=\log_2 X+\log_3 X-5/2$ in each odd class modulo $4$.
For both families the discrepancy is $O_{\sigma_0}((\log X\log_2 X)^{-\sigma})$
uniformly for $1/2<\sigma_0\le\sigma\le1$.

\pdfbookmark[1]{Contents}{overview}
\begingroup
\setlength{\parskip}{0pt}
\renewcommand{\baselinestretch}{.975}\small
\tableofcontents
\endgroup
\newpage
\groupentry{Main results}
\section{Distribution theorems for quadratic characters}\label{intro}
\subsection{Fundamental discriminants and prime moduli in the strip}
Assume GRH for primitive nonprincipal quadratic $L$-functions throughout.
Fix $1/2<\sigma<1$ and put $m=\tfrac12\log\zeta(2\sigma)$. Write $\log_j$
for the $j$-fold iterated logarithm. Under the uniform measure $\pr$ on
the chosen family, define the upper and lower tails by
\[
 \Phi_X(u)=\pr\big(L(\sigma,\chi)>e^{m+u}\big),\qquad
 \Psi_X(u)=\pr\big(L(\sigma,\chi)<e^{m-u}\big).
\]
Here $L(\sigma,\chi)>0$ by GRH. The two constants below are
\[
 H_\sigma=\int_0^\infty\frac{x^{1-1/\sigma}}{\cosh^2x}\diff x,\qquad
 U_\sigma=\frac{H_\sigma}{1-\sigma}
 (0.194\sqrt{2\sigma-1})^{(1-\sigma)/\sigma}
 \left(\frac{2\sigma-1}{6}\right)^{1-\sigma}.
\]

\begin{theorem}\label{logthm}
Let $\chi_D(n)=(D/n)$ be the Kronecker symbol, where $D$ runs over
fundamental discriminants $1<|D|\le X$. One may fix the sign of $D$.
Uniformly as $u\to\infty$ in the range
\begin{equation}\label{extended}
 {\color{blueink}\displaystyle u\le U_\sigma\,\threshold,}
\end{equation}
we have
\[
 \color{blueink}\log\Phi_X(u)\sim\log\Psi_X(u)\sim -(1-\sigma)
 \left[u\left(\frac{\log u}{H_\sigma}\right)^\sigma\right]^{1/(1-\sigma)}.
\]
More precisely, for every fixed integer $J\ge0$,
\begin{equation}\label{expansion}
 \frac{-\log\Phi_X(u)}
 {(1-\sigma)\big[u(\log u/H_\sigma)^\sigma\big]^{1/(1-\sigma)}}
 =\sum_{j=0}^J\frac{P_j(\log_2 u)}{(\log u)^j}
 +O_{\sigma,J}\left(\left(\frac{\log_2 u}{\log u}\right)^{J+1}\right).
\end{equation}
The same expansion holds for $\Psi_X$. Here $P_0=1$ and $\deg P_j\le j$.
\end{theorem}

For prime moduli let $S=\sum_q\eps_q\atanh(q^{-\sigma})$, where $q$ runs
over primes and the $\eps_q$ are independent uniform signs. Put
$K(r)=\log\E e^{rS}$.
\begin{theorem}\label{primethm}
For the Legendre symbols $\chi_p(n)=(n/p)$ with $2<p\le X$, write
$\Phi_X^{\rm p}$ and $\Psi_X^{\rm p}$ for the two tails, each normalized by
$\pi(X)-1$.
Uniformly as $u\to\infty$ in \eqref{extended},
\[
 \color{blueink}\log\Phi_X^{\rm p}(u)\sim\log\Psi_X^{\rm p}(u)\sim -(1-\sigma)
 \left[u\left(\frac{\log u}{H_\sigma}\right)^\sigma\right]^{1/(1-\sigma)}.
\]
Expansion \eqref{expansion} holds for both tails with the same $P_j$.
If $u\to\infty$ and $u=o\big(\xscale\big)$, then
\begin{equation}\label{primeequiv}
 \Phi_X^{\rm p}(u)\sim\Psi_X^{\rm p}(u)\sim
 \frac{\exp(K(r)-ru)}{r\sqrt{2\pi K''(r)}},\qquad K'(r)=u .
\end{equation}
All these statements hold in either odd class modulo $4$ after normalization
by the number of primes in that class.
\end{theorem}

\head{Precision in the enlarged range.}
Theorem~\ref{strongthm} compares each tail to its own model.
At a fixed positive fraction of the endpoint in \eqref{extended} it gives
two-sided bounds and an $O_\sigma(1)$ error in the logarithm.
This suffices for every fixed order in \eqref{expansion}. In the smaller
range of \eqref{primeequiv} the relative error tends to zero.
Section~\ref{gain} derives the counting exponent and identifies the
lower bound already implicit in \cite[Theorem~1.4]{DYZZ}.

\newpage

\subsection{Prime moduli at \texorpdfstring{$s=1$}{s = 1}}\label{one}
Here $\chi_p(n)=(n/p)$ and $\pr$ is uniform on odd primes $p\le X$, or on
those in either fixed odd class modulo $4$. Write $\gamma$ for Euler's constant.
The subscript $X$ marks the arithmetic tails. We omit it for the corresponding
model probabilities. At one the two arithmetic tails are
\[
 \Phi_{X,1}(\tau)=\pr\big(L(1,\chi_p)>e^\gamma\tau\big),\qquad
 \Psi_{X,1}(\tau)=\pr\big(L(1,\chi_p)<\zeta(2)e^{-\gamma}/\tau\big).
\]
For independent uniform signs $\eps_q$ indexed by primes, put
\[
 \mathcal L_1=\prod_q(1-\eps_q/q)^{-1},\quad
 \Phi_1(\tau)=\PP(\mathcal L_1>e^\gamma\tau),\quad
 \Psi_1(\tau)=\PP(\mathcal L_1<\zeta(2)e^{-\gamma}/\tau).
\]
Reversing every sign replaces $\mathcal L_1$ by $\zeta(2)/\mathcal L_1$,
so $\Phi_1(\tau)=\Psi_1(\tau)$.

\begin{theorem}\label{oneTH}
Assume GRH as above. Uniformly in the range
\begin{equation}\label{oneR}
 {\color{blueink}\displaystyle
 2\le\tau\le\log_2 X+\log_3 X-\tfrac52,}
\end{equation}
we have
\begin{equation}\label{oneRel}
 \left|\frac{\Phi_{X,1}(\tau)}{\Phi_1(\tau)}-1\right|
 +\left|\frac{\Psi_{X,1}(\tau)}{\Psi_1(\tau)}-1\right|
 \ll \frac{e^\tau}{\log X\log_2 X},
 \qquad \Phi_{X,1}(\tau)\asymp\Psi_{X,1}(\tau)\asymp\Phi_1(\tau).
\end{equation}
Let $B_0=\gamma+\log(4/\pi)=0.8187801401\ldots$. As $\tau\to\infty$
in \eqref{oneR}, for every fixed integer $J\ge0$,
\begin{equation}\label{oneExpansion}
 {\color{blueink}\displaystyle
 \log\Phi_{X,1}(\tau)=-\frac{e^{\tau-B_0}}{\tau}
 \left(1+\sum_{j=1}^J\frac{\beta_j}{\tau^j}
 +O_J\left(\frac{1}{\tau^{J+1}}\right)\right).}
\end{equation}
The expansion for $\log\Psi_{X,1}(\tau)$ has the same coefficients.
They are independent of the residue class. In particular,
$\beta_1=1.6594744197\ldots$ and $\beta_2=2.8358937027\ldots$.
\end{theorem}

\head{Increase in the range.}
Lamzouri~\cite[Theorem~1.10]{LP} obtained the leading logarithmic
asymptotic for the prime upper tail unconditionally up to
$\tfrac12\log_2 X-2\log_3 X$. His Remark~1.11 gives the GRH range
up to $\log_2 X-2\log_3 X-C_2$ using the complex moments of Holmin,
Jones, Kurlberg, McLeman and Petersen~\cite[Theorem~3.3]{HJKMP}.
Theorem~\ref{oneTH} increases this latter endpoint by $3\log_3 X+O(1)$
and gives both tails to every fixed order. We have
$\Phi_{X,1}(\tau)\sim\Psi_{X,1}(\tau)\sim\Phi_1(\tau)$ if
$e^\tau=o(\log X\log_2 X)$. At the endpoint the error scale in
\eqref{oneRel} is $e^{-5/2}$, and we use the separate two-sided bounds.

\head{Counting primes.}
For any fixed $c\ge5/2$ put $\tau=\log_2 X+\log_3 X-c$.
Then the number of primes in either event, also in each fixed odd class, is
\[
 X^{\,1-e^{-c-B_0}+o(1)}.
\]
Indeed $e^\tau/\tau\sim e^{-c}\log X$, so \eqref{oneExpansion} and the
prime number theorem give this count. At $c=5/2$ the exponent is
$0.9638030399\ldots$. Sections~\ref{onesaddle}--\ref{oneproof}
prove Theorem~\ref{oneTH}.

\head{Extreme values and counts.}
Under GRH, Granville and Soundararajan~\cite[Theorem~5a]{GS} obtained
$\gg_\eps\sqrt X$ primes on each side at the higher level
$\log_2 p+\log_3 p-\log(2\log 2)-\eps$.
For a lower-tail count with prescribed local conditions see
\cite[Theorem~1.17]{DYZZ}. In \eqref{oneR} we determine the exponent
of $X$ in each count and compare the probabilities with their model.

For all fundamental discriminants, Dong and Wang~\cite[Theorems~1.1--1.2]{DW}
give a relative comparison and expansions of both logarithms under GRH
up to $\log_2 X+\log_3 X-12$. Their Euler product includes local
zeros. We use the sign model here and adapt their weighted truncation.
\newpage
\subsection{Discrepancy between the arithmetic and model distributions}\label{cdfintro}
For this comparison we allow $\sigma$ to vary up to and including $1$.
A tilde indicates the distribution function at the original threshold $x$.
For either family put
\[
 \widetilde\Psi_X(x)=\pr\big(L(\sigma,\chi)\le x\big),\qquad
 \widetilde\Psi(x)=\PP(\mathcal L\le x),\qquad
 \mathcal L=\prod_q(1-X_q q^{-\sigma})^{-1}.
\]
For $1/2<\sigma<1$ the connection with the two tails is
\[
 \Phi_X(u)=1-\widetilde\Psi_X(e^{m+u}),\qquad
 \Psi_X(u)=\widetilde\Psi_X(e^{m-u}-).
\]
The left limit preserves the strict lower inequality at a possible atom.
The variables $X_q$ are independent over primes $q$. The table specifies
the law to use in each row, including at $q=2$.
\begin{center}
\renewcommand{\arraystretch}{1.55}
\begin{tabular}{@{}lccc@{}}
\hline
Family & $\PP(X_q=0)$ & $\PP(X_q=1)$ & $\PP(X_q=-1)$\\
\hline
Fundamental $D$, $1<|D|\le X$ & $\dfrac1{q+1}$ & $\dfrac q{2(q+1)}$ & $\dfrac q{2(q+1)}$\\[3pt]
Odd primes $p\le X$ & $0$ & $1/2$ & $1/2$\\
\hline
\end{tabular}
\end{center}
In the first row $X_q=0$ accounts for $q\mid D$. In the second row only
$p=q$ gives a zero at $q$, and its proportion tends to zero.

\begin{theorem}\label{cdfthm}
Assume GRH. Fix $1/2<\sigma_0<1$. For each family, uniformly for
$\sigma_0\le\sigma\le1$,
\begin{equation}\label{cdfbound}
 {\color{blueink}\displaystyle
 \sup_{x>0}|\widetilde\Psi_X(x)-\widetilde\Psi(x)|\ll_{\sigma_0}
 \frac{1}{\errscale}.}
\end{equation}
The same estimate holds on fixing the sign of $D$ or the odd residue
class of $p$ modulo $4$, with the corresponding normalization.
More precisely, for every fixed $A>0$ and all $x>0$,
\begin{equation}\label{cdfweight}
 {\color{blueink}\displaystyle
 |\widetilde\Psi_X(x)-\widetilde\Psi(x)|\ll_{\sigma_0,A}
 \frac{\min(x^A,x^{-A})}{\errscale}.}
\end{equation}
The model has a smooth positive density $\widetilde\Psi'$ on $(0,\infty)$. Uniformly
for $x>0$ and $0<h\le1$,
\begin{equation}\label{cdflocal}
 \pr\big(x<L(\sigma,\chi)\le x+h\big)
 =h\widetilde\Psi'(x)+O_{\sigma_0}\!\left(h^2+\frac1{\errscale}\right).
\end{equation}
\end{theorem}

\head{At one.}
For all fundamental discriminants together, \eqref{cdfbound} recovers
the GRH estimate of Dong and Wang~\cite[Corollary~1.4]{DW}.
For prime conductors the model at one is $\mathcal L_1$ of
Section~\ref{one}, also in each odd class modulo $4$.

\head{A threshold that separates the models.}
At $x=\sqrt{\zeta(2\sigma)}$ the prime model gives exactly $1/2$,
whereas the full model gives strictly more than $1/2$. Thus even at this
single point interchanging the two models would give a nonvanishing
error. Section~\ref{cdfapps} proves this distinction and gives explicit
integrals for both distribution functions.

\head{Earlier estimates.}
Elliott~\cite[Theorem~1]{E} obtained an unconditional discrepancy
$O((\log_3 X)^{-2})$ for $|L(s,\chi_p)|$ over primes in a region
including each fixed real $1/2<\sigma\le1$.
See also \cite[Theorem~1.1]{HM}. Peng and Xiao~\cite{PX} studied the
discrepancy for fundamental discriminants in the strip. Our proof in
Section~\ref{cdfproof} treats both models and all four subfamilies
uniformly up to $\sigma=1$. For rare events \eqref{oneRel} and
\eqref{strongrel} give relative estimates.
\newpage

\section{How much the range increases}\label{gain}
In Sections~\ref{gain}--\ref{end} we return to fixed $1/2<\sigma<1$.
Theorems~\ref{logthm} and \ref{primethm} reach the same range. At $\sigma=3/4$
both include $u\le 1.59(\log X)^{1/4}/(\log_2 X)^{3/4}$.
The larger range comes from estimating exponential moments of higher order.
For either family under GRH the following scales hold up to constants
depending on $\sigma$.
\begin{center}
\renewcommand{\arraystretch}{1.9}
\begin{tabular}{@{}lcc@{}}
\hline
Approximation & Range of $|s|$ after truncation & Scale of $u$\\
\hline
Single Taylor cutoff & $(\log X)^\sigma$ & $\dfrac{(\log X)^{1-\sigma}}{\log_2 X}$\\[4pt]
Weighted prime blocks & $\errscale$ & $\displaystyle\threshold$\\[3pt]
\hline
\textcolor{teal}{\textbf{Factor gained}} & $(\log_2 X)^\sigma$ &
$\boldsymbol{(\log_2 X)^{1-\sigma}}$\\
\hline
\end{tabular}
\end{center}
Both rows concern complex moments after removing a small exceptional
set. Section~\ref{complexsec} derives the first row. In the second, we
keep the small primes in product form and increase the cost of each
Taylor coefficient with the index of its prime block. We adapt the
weighted truncation of Dong and Wang~\cite[Section~2]{DW} to the
growth of $\sum q^{-\sigma}$ over successive blocks.
Lemma~\ref{complex} gives the comparison, which Section~\ref{end}
converts into Theorem~\ref{strongthm}.

\head{Comparison with Lamzouri.}
Lamzouri~\cite[Theorem 1.6]{L} estimates the upper tail of $\log|L(\sigma,\chi_D)|$
over fundamental
discriminants up to a small multiple of $(\log X\log_4 X)^{1-\sigma}/\log_2 X$.
The ratio of the threshold scales is
\[
 \threshold
 \ \bigg/\ \frac{(\log X\log_4 X)^{1-\sigma}}{\log_2 X}
 =\left(\frac{\log_2 X}{\log_4 X}\right)^{1-\sigma}\longrightarrow\infty.
\]
Both estimates concern fundamental discriminants. Lamzouri's theorem
is unconditional, whereas we assume GRH. The fixed shift $m$ does not
affect the ratio of scales. The leading constants agree, since two
integrations by parts give
\[
 \int_0^\infty\frac{\log\cosh t}{t^{1+1/\sigma}}\diff t
 =\frac{\sigma^2H_\sigma}{1-\sigma}.
\]
For unconditional small-value counts at the scale
$(\log X\log_3 X)^{1-\sigma}/\log_2 X$, see
\cite[Theorem~1.5]{DYZZ}.

\head{Counting consequence of Theorems~\ref{logthm} and \ref{primethm}.}
For fixed $0<c\le U_\sigma$ and either sign, GRH gives
\begin{equation}\label{count}
 \#\left\{\chi:\ \pm\log L(\sigma,\chi)>c\,\threshold\right\}
 =X^{\,1-\left((1-\sigma)c/H_\sigma^\sigma\right)^{1/(1-\sigma)}+o(1)}.
\end{equation}
Indeed, at this threshold $\log u\sim(1-\sigma)\log_2 X$. Substitution
in Theorems~\ref{logthm} and \ref{primethm} gives \eqref{count}, since each family has size $X^{1+o(1)}$.
Section~\ref{end} allows the bounded shift $m$ even at $c=U_\sigma$.
Fixing the sign of $D$ or the class of $p$ modulo $4$ leaves the
exponent unchanged. A relative asymptotic for the count follows
from \eqref{equiv} when the coefficient tends to zero and the
threshold tends to infinity.

\head{Comparison with large-value results.}
For lower bounds on this scale see Darbar and Maiti~\cite[Theorems~4--5]{DM}
and Lamzouri~\cite[Theorem~1.8]{L}. For the full family, the case of
order two in \cite[Theorems~1.1--1.2]{Lfixed} gives unconditional
existence results. We next explain how \cite[Theorem~1.4]{DYZZ}
already gives the lower bound in \eqref{count}.
\newpage

\head{A matching lower bound from earlier work.}
Write $M_\pm(X,c)$ for either count in \eqref{count} and put
\[
 a=\left(\frac{(1-\sigma)c}{H_\sigma}\right)^{1/(1-\sigma)}.
\]
For every fixed $0<c\le U_\sigma$ we claim that
\cite[Theorem~1.4]{DYZZ} gives
\[
 \liminf_{X\to\infty}\frac{\log M_\pm(X,c)}{\log X}
 \ge 1-aH_\sigma
 =1-\left(\frac{(1-\sigma)c}{H_\sigma^\sigma}\right)^{1/(1-\sigma)} .
\]
We give the details since the optimization and the endpoint restriction
are relevant to the comparison. Quadratic GRH suffices in the proof
of \cite[Section~3.4]{DYZZ}. The Euler product approximation there
uses \cite[Lemma~2.1(3)]{DYZZ} for $\chi_D$, and for odd squarefree $n>1$
every twist of $(\cdot/n)$ by a character modulo $8$ is nonprincipal
and quadratic.

\head{Choice of the local means.}
Let $h(p)=-p\log p-(1-p)\log(1-p)$ with $0\log0=0$, and put
$J(v)=\log 2-h((1-v)/2)$. The cost $C_*$ of \cite[(1.5)]{DYZZ}
satisfies
\[
 C_*(v)\le h\big((1-\sqrt{1-v^2})/2\big)
\]
by choosing $\sqrt{1-v^2}$ in the minimum there.
The cited theorem requires a compactly supported step function $v$
with values in $[0,1]$ satisfying
\[
 \int_0^\infty C_*(v(x))\diff x<\tfrac12,\qquad
 c<\int_0^\infty x^{-\sigma}v(x)\diff x,\qquad
 \int_0^\infty J(v(x))\diff x<\tau<1.
\]
First consider $v_a(x)=\tanh((a/x)^\sigma)$ without the support restriction. Substitution of $y=(a/x)^\sigma$
and integration by parts, using $(J(\tanh y))'=y\sech^2y$, give
\[
 \int_0^\infty x^{-\sigma}v_a(x)\diff x
 =\frac{a^{1-\sigma}H_\sigma}{1-\sigma}=c,\qquad
 \int_0^\infty J(v_a(x))\diff x=aH_\sigma .
\]

\head{Checking the cost at the endpoint.}
Put $\lambda=2\sigma-1$. For $x=at$, $t>1$, the argument of $h$
in our bound for $C_*$ is at most $t^{-2\sigma}/2$.
Using $h(p)\le p\log(e/p)$ there and $h(p)\le\log 2$ for $t\le1$, we get
\[
 \int_0^\infty C_*(v_a(x))\diff x
 \le a\left(\log 2+\frac{1+\log 2}{2\lambda}+\frac{\sigma}{\lambda^2}\right)
 \le \frac{0.194\,e^{1/e}}6\left(\log 2+\frac{1+\log 2}{2}+1\right)<0.119.
\]
Indeed $a\le(0.194\sqrt\lambda)^{1/\sigma}\lambda/6$ and
$\lambda^{-\lambda/(1+\lambda)}\le e^{1/e}$.
The power series of $J$ gives $J(v)\le v^2\log 2$, whence
$aH_\sigma\le a(1+1/\lambda)\log 2<1$.

\head{Passing to step functions.}
Fix $aH_\sigma<\tau<1$ and choose $a'>a$ sufficiently close to $a$.
For $v_{a'}$ the integrated entropy majorant remains below $1/2$
and the $J$-integral remains below $\tau$, while the middle integral
exceeds some $c'>c$. Truncate $v_{a'}$ to a compact subinterval of
$(0,\infty)$ and approximate it uniformly there by step functions,
setting them to zero elsewhere. Continuity of $J$ and of the entropy
majorant ensures that all three strict inequalities hold with $c'$.

Apply \cite[Theorem~1.4]{DYZZ} on $(X/2,X]$ with coefficient $c'$.
The scales at $X/2$ and $X$ are asymptotic, so at least
$(X/2)^{1-\tau}$ prime discriminants satisfy the strict inequality
in \eqref{count} for large $X$. The result holds for either sign of
$D$, even with $\chi_D(2)$ fixed to the chosen tail sign.
This yields both prime classes separately and hence each corresponding
full-family lower bound. Let $X\to\infty$ and then $\tau\downarrow aH_\sigma$.
Theorems~\ref{logthm} and~\ref{primethm} supply the matching upper
bound and the uniform higher-order expansions.
\newpage

\section{Relative comparison with the random Euler product}\label{modelsec}
The limiting law for prime conductors goes back to Elliott~\cite{E}.
For each prime $q$ choose an independent variable $X_q$ with
\[
 \PP(X_q=0)=w_q,\qquad \PP(X_q=1)=\PP(X_q=-1)=\tfrac12(1-w_q).
\]
Take $w_q=0$ for prime conductors and $w_q=1/(q+1)$ over all fundamental
discriminants. The latter probability is the limiting
proportion of $D$ divisible by $q$, including $q=2$.
Define
\[
 a_q=-\tfrac12\log(1-q^{-2\sigma}),\qquad b_q=\atanh(q^{-\sigma}),
 \qquad m=\sum_q a_q=\tfrac12\log\zeta(2\sigma).
\]
Since $\sum_q(a_q+b_q^2)<\infty$, the following sums converge almost surely
and in mean square. The local identity $-\log(1-xq^{-\sigma})=b_qx+a_qx^2$
for $x=0,\pm1$ gives, for $\mathcal L=\prod_q(1-X_q q^{-\sigma})^{-1}$,
\[
 \pm(\log\mathcal L-m)\ \overset{\rm law}{=}\
 S_\pm=\sum_q\big(b_qX_q\mp a_q(1-X_q^2)\big).
\]
Omitting $X$ from the tail notation gives the model probabilities
\[
 \Phi(u)=\PP(S_+>u),\qquad \Psi(u)=\PP(S_->u).
\]
For prime conductors the two model tails coincide. With the independent
signs of Section~\ref{intro}, write $S=\sum_q b_q\eps_q$ and
\[
 \Phi^{\rm p}(u)=\Psi^{\rm p}(u)=\PP(S>u),\qquad
 K(r)=\log\E e^{rS}=\sum_q\log\cosh(rb_q).
\]
All moment products converge locally uniformly by the same summability,
and bounded second moments give uniform integrability of the exponentials.
In both families we use the \emph{same} $r=r(u)\ge0$ defined by $K'(r)=u$.
Section~\ref{saddle} proves existence and uniqueness. We omit the superscript
$\mathrm p$ when a formula applies to either family.

\begin{theorem}\label{strongthm}
In either family, uniformly for $0\le u\le U_\sigma\,\xscale$, we have
\begin{equation}\label{strongrel}
 \begin{gathered}
 \left|\frac{\Phi_X(u)}{\Phi(u)}-1\right|
 +\left|\frac{\Psi_X(u)}{\Psi(u)}-1\right|
 \ll_\sigma\frac{1+r}{\errscale},\\
 \Phi_X(u)\asymp_\sigma\Phi(u),\qquad
 \Psi_X(u)\asymp_\sigma\Psi(u).
 \end{gathered}
\end{equation}
If $u\to\infty$ and $u=o\big(\xscale\big)$, then
\begin{equation}\label{equiv}
 \Phi_X(u)\sim\Phi(u)\sim
 \frac{e^{-ru}\E e^{rS_+}}{r\sqrt{2\pi K''(r)}},\qquad
 \Psi_X(u)\sim\Psi(u)\sim
 \frac{e^{-ru}\E e^{rS_-}}{r\sqrt{2\pi K''(r)}}.
\end{equation}
\end{theorem}

\head{Precision and bounded shifts.}
By Section~\ref{series}, $r(u)\sim(u\log u/H_\sigma)^{\sigma/(1-\sigma)}$.
At a fixed positive fraction of the endpoint, $r\asymp\errscale$.
The second line of \eqref{strongrel} then bounds the logarithmic error
by $O_\sigma(1)$, which suffices for \eqref{expansion} and \eqref{count}.
In \eqref{equiv} the first line gives relative error $o(1)$.
For every fixed $B>0$, the proof in Section~\ref{end} gives
\eqref{strongrel} up to $U_\sigma\,\xscale+B$ for sufficiently large
$X$ depending on $\sigma$ and $B$.

\head{Absolute and relative errors.}
For the upper tail at $x=e^{m+u}$, \eqref{strongrel} improves the
absolute error bound in \eqref{cdfbound} by the factor
$(1+r)\Phi(u)$, which tends to zero by \eqref{ternary}.
For the strict lower tail take the left limit at $x=e^{m-u}$
and replace $\Phi$ by $\Psi$.
\newpage

\section{Prime moduli and the two classes modulo 4}\label{primecase}
For each odd prime $p$ the Legendre symbol $\chi_p(n)=(n/p)$ has
fundamental discriminant $p$ if $p\equiv1\bmod4$ and $-p$ if
$p\equiv3\bmod4$. Thus the two classes correspond to the two signs of the
discriminant. In Theorem~\ref{primethm} the upper and lower tails count,
respectively,
\[
 L(\sigma,\chi_p)>\sqrt{\zeta(2\sigma)}\,e^u
 \qquad\text{and}\qquad
 L(\sigma,\chi_p)<\sqrt{\zeta(2\sigma)}\,e^{-u}.
\]

\head{Proof of Theorem~\ref{primethm}.}
At a fixed prime $q$, the local value $\chi_p(q)$ vanishes only when
$p=q$. Section~\ref{shortsec} proves the joint sign average for each odd
class modulo $4$. Hence the random Euler product for prime conductors is
\[
 \prod_q(1-\eps_q q^{-\sigma})^{-1}=e^{m+S}
          \ \overset{\rm law}{=}\ e^{m-S}.
\]
Consequently $\Phi^{\rm p}(u)=\Psi^{\rm p}(u)$ and $\E e^{rS_\pm}=e^{K(r)}$ in
Theorem~\ref{strongthm}. Equation~\eqref{equiv} now gives \eqref{primeequiv}.
Throughout \eqref{extended}, the two-sided estimate in \eqref{strongrel}
and the saddle calculation in Sections~\ref{saddle}--\ref{local} give
\[
 \log\Phi_X^{\rm p}(u)=K(r)-ru+O_\sigma(\log(2+u)),
 \qquad
 \log\Psi_X^{\rm p}(u)=K(r)-ru+O_\sigma(\log(2+u)).
\]
By Section~\ref{series} this gives \eqref{expansion} to every fixed order,
including the leading asymptotic of Theorem~\ref{primethm}.\hfill$\square$

\head{Counts in the two residue classes.}
For $a=1,3$, uniformly for $0\le u\le U_\sigma\,\xscale$, we have
\begin{align*}
 &\#\left\{2<p\le X:\ p\equiv a\bmod 4,\quad
     \pm\log\frac{L(\sigma,\chi_p)}{\sqrt{\zeta(2\sigma)}}>u\right\}\\
 &\hspace{4em}=\frac{\pi(X)-1}{2}\,\Phi^{\rm p}(u)
  \left(1+O_\sigma\left(\frac{1+r}{\errscale}\right)\right).
\end{align*}
Thus in the range of \eqref{primeequiv} each class supplies half of each
tail asymptotically. At a fixed positive fraction of the endpoint we have
two-sided bounds of order $\pi(X)\Phi^{\rm p}(u)$ for each count. More explicitly,
for fixed $0<c\le U_\sigma$,
\[
 \#\left\{2<p\le X:\ p\equiv a\bmod 4,\quad
    \pm\log L(\sigma,\chi_p)>c\,\threshold\right\}
 =X^{\,1-(c/C_\sigma)^{1/(1-\sigma)}+o(1)}
\]
with $C_\sigma=H_\sigma^\sigma/(1-\sigma)$ as in Section~\ref{max}.

\head{Proof of the counting formulas.}
Multiply \eqref{strongrel} by the number of primes in the class. The prime
number theorem modulo $4$ gives $(\pi(X)-1)(1+O(1/\log X))/2$ for this
number. The relative error is absorbed by the one displayed above.
The final count follows from \eqref{count} applied to the same class.\hfill$\square$

\head{Comparison at $\boldsymbol{\sigma=3/4}$.}
Under GRH, Lamzouri~\cite[Theorem~1.8]{L} gives $\gg\sqrt X$ primes
in each tail with leading coefficient
$4(2\log 2)^{-1/4}=3.686346\ldots$ in the threshold for
$\pm\log L(\sigma,\chi_p)$. Dong, Yang, Zhao and Zhou~\cite[Theorems~1.1
and~1.3]{DYZZ} increase that coefficient. Our distribution range ends
at the smaller coefficient $U_{3/4}=1.594186\ldots$. At this endpoint
we obtain $X^{0.991520\ldots+o(1)}$ primes in each tail and each class,
with the higher-order terms in the logarithm given by \eqref{expansion}.
\newpage

\section{How the conductor changes the tails}\label{diff}
For prime conductors $\Phi^{\rm p}=\Psi^{\rm p}$. For general discriminants the primes
dividing $D$ remove local Euler factors. They change the size of each tail
even though Theorems~\ref{logthm} and \ref{primethm} give the same expansion for its logarithm.

\begin{theorem}\label{comparison}
Let $\Phi_X,\Psi_X$ denote the tails over all fundamental discriminants
and $\Phi_X^{\rm p},\Psi_X^{\rm p}$ their prime counterparts. Then
as $u\to\infty$ with $u=o\big(\xscale\big)$,
\begin{equation}\label{fullprime}
 {\color{blueink}\displaystyle
 \frac{\Phi_X(u)}{\Phi_X^{\rm p}(u)}
 \sim\frac{\Psi_X(u)}{\Psi_X^{\rm p}(u)}
 \sim \frac{\zeta(2)e^{-\gamma}}{\log(r^{1/\sigma})}
 \sim \frac{(1-\sigma)\zeta(2)e^{-\gamma}}{\log u}.}
\end{equation}
The relation holds with $\asymp_\sigma$ in place of $\sim$ throughout
\eqref{extended} as $u\to\infty$. Furthermore, if
$r^2\log r=o\big(\errscale\big)$ and $u\to\infty$, then
\begin{equation}\label{catalan}
 \frac{\Psi_X(u)}{\Phi_X(u)}-1
 \sim\frac{2}{r\log r}\sum_{j=0}^\infty\frac{(-1)^j}{(2j+1)^2}.
\end{equation}
\end{theorem}
Write $G$ for Catalan's constant, the series in \eqref{catalan}.
In the prime model the two tails coincide. In the full model the
coupling in Section~\ref{asymmetry} gives $\Psi(u)\ge\Phi(u)$.
The strict arithmetic inequality $\Psi_X(u)>\Phi_X(u)$ follows for
sufficiently large $X$ in the range of \eqref{catalan}.

\head{Proof of \eqref{fullprime}.}
By \eqref{strongrel}, the arithmetic-to-model ratios tend to one in
the stated smaller range and stay bounded above and away from zero
throughout \eqref{extended}. Section~\ref{zeros}, equation~\eqref{ternary},
gives the common factor $\zeta(2)e^{-\gamma}/\log(r^{1/\sigma})$
in the model ratios. Finally \eqref{rseries} gives
$\log(r^{1/\sigma})\sim(\log u)/(1-\sigma)$. This proves
\eqref{fullprime}. Section~\ref{asymmetry} proves \eqref{catalan}.\hfill$\square$

\head{Ratio of the counts.}
With both signs of $D$ included, the full family has size
$6X/\pi^2+O(\sqrt X)$ by squarefree counting. The prime family has size
asymptotic to $X/\log X$. Consequently in the range of \eqref{fullprime},
\[
 \frac{\#\{1<|D|\le X:\ \pm\log(L(\sigma,\chi_D)/e^m)>u\}}
      {\#\{2<p\le X:\ \pm\log(L(\sigma,\chi_p)/e^m)>u\}}
 \sim e^{-\gamma}\frac{\log X}{\log(r^{1/\sigma})}.
\]
Here and below $D$ always runs over fundamental discriminants and $p$ over
primes. The factors $6/\pi^2$ and $\zeta(2)$ cancel. The same ratio holds
for a fixed sign of $D$ and the corresponding prime class modulo $4$.

\head{Example at $\boldsymbol{\sigma=3/4}$.}
For $u=(\log X)^{1/4}/(\log_2 X)^{7/8}$ one has
$\log(r^{1/\sigma})\sim\log_2 X$. The probability in the full family is
asymptotic to $\zeta(2)e^{-\gamma}/\log_2 X$ times the prime probability,
while the count is larger by a factor asymptotic to
$e^{-\gamma}\log X/\log_2 X$. In this example both counts are $X^{1+o(1)}$.

\head{Resolving the two effects.}
The missing local factors first reduce both full-family tails by a
factor of order $1/\log r$. A second effect appears when comparing
the two tails within that family. The sign of the shift at $X_q=0$
changes, and the primes $q\asymp r^{1/\sigma}$ give the leading
difference. To see it in the arithmetic distribution, the error in
\eqref{strongrel} must be smaller than $1/(r\log r)$.
For example, at $\sigma=3/4$ the choice $u=(\log X)^{1/10}$ gives
$r\asymp(\log X)^{3/10}(\log_2 X)^3$ and satisfies the extra
condition in \eqref{catalan}.
\newpage

\section{The conjectural maximum}\label{max}
Lamzouri~\cite[before Theorem 1.6]{L} predicted the order of the maximum
for fundamental discriminants. Both models predict the same leading constant,
\[
 C_\sigma=\frac{H_\sigma^\sigma}{1-\sigma}
 =\frac1{1-\sigma}
 \left(\int_0^\infty\frac{x^{1-1/\sigma}}{\cosh^2x}\diff x\right)^\sigma.
\]
\begin{conjecture}
For fixed $1/2<\sigma<1$, as $X\to\infty$,
\[
 {\color{blueink}\displaystyle
 \max_{\substack{1<|D|\le X\\ D\ \mathrm{fundamental}}}L(\sigma,\chi_D)=
 \exp\left\{\big(C_\sigma+o(1)\big)\threshold\right\}.}
\]
The same leading constant is predicted for either sign of $D$ separately,
and for the subfamily of prime conductors,
\[
 \color{blueink}\max_{\substack{2<p\le X\\p\ \mathrm{prime}}} L(\sigma,\chi_p)
 =\exp\left\{\big(C_\sigma+o(1)\big)\threshold\right\}.
\]
\end{conjecture}

\head{Derivation.}
For every fixed $c>0$, Sections~\ref{saddle}--\ref{zeros} give
\[
 \Phi\left(c\,\threshold\right)
   =X^{-(c/C_\sigma)^{1/(1-\sigma)}+o(1)}.
\]
The calculation in the model has no restriction from character averages.
A bounded shift of the threshold leaves the exponent unchanged. For
$n=X^{1+o(1)}$ samples the expected count is therefore
$X^{1-(c/C_\sigma)^{1/(1-\sigma)}+o(1)}$. Its exponent changes sign at $c=C_\sigma$.

\head{Independent samples.}
Let $\mathcal L^{(1)},\mathcal L^{(2)},\dots$ be independent copies of the
corresponding Euler product. With $n$ the family size and $n\Phi(u_X)=1$,
we have $u_X\sim C_\sigma\,\xscale$. In fact, almost surely,
\[
 \max_{j\le n}\log\mathcal L^{(j)}=m+u_X+o(1).
\]
By Section~\ref{zeros}, $-(\log \Phi)'(u)\sim r(u)$. For fixed $\epsilon>0$,
$r(u_X+t)\sim r(u_X)\sim(\log X\log_2 X/H_\sigma)^\sigma$ uniformly for
$|t|\le\epsilon$. Thus
\[
 n\Phi(u_X\pm\epsilon)=\exp\{(\mp\epsilon+o(1))r(u_X)\}.
\]
The upper exceedance probability is at most $n\Phi(u_X+\epsilon)$.
The probability of missing the lower level is at most
$\exp\{-n\Phi(u_X-\epsilon)\}$. Both bounds are summable along $X=2^k$.
Borel--Cantelli and a sequence $\epsilon\downarrow0$ prove the claim there.
Since the family size grows by a bounded factor on doubling and
$u_{2X}-u_X=o(1)$ by the derivative estimate, monotonicity completes the proof.

\head{Arithmetic limitation.}
At $\sigma=3/4$ we get $C_\sigma=5.253444777\ldots$ and
$U_\sigma=1.594186635\ldots$. The model quantile $u_X$ lies beyond \eqref{extended}.
Section~\ref{numerics} gives the next term in $u_X$.

\head{Prime conductors at one.}
For $\tau=\log_2 X+\log_3 X+c$ with fixed $c$, the model calculation
in Sections~\ref{onesaddle} and \ref{oneproof} gives
$\Phi_1(\tau)=X^{-e^{c-B_0}+o(1)}$. Setting the exponent of the expected
count to zero gives the prediction
\[
 \color{blueink}
 \max_{\substack{2<p\le X\\ p\ \mathrm{prime}}} L(1,\chi_p)
 =e^\gamma\big(\log_2 X+\log_3 X+B_0+o(1)\big).
\]
This is a conjecture. The indicated level lies beyond \eqref{oneR}.
\newpage

\groupentry{Random Euler products}
\section{The saddle for independent signs}\label{saddle}
Convexity follows from $K''(r)=\sum b_q^2\sech^2(rb_q)>0$ and $K'(0)=0$.
As $r\to\infty$, put $R=r^{1/\sigma}$, $d=\sigma/(1-\sigma)$ and
\[
 G_j=\int_0^\infty \tanh x\, x^{-1/\sigma}(\log x)^j\diff x .
\]
These integrals converge at both ends since $1<1/\sigma<2$. Integration
by parts gives $G_0=dH_\sigma$. For each fixed integer $J\ge0$,
\begin{equation}\label{kp}
 K'(r)=r^{1/d}\left(\sum_{j=0}^J\frac{G_j}{(\log r)^{j+1}}
                   +O_{\sigma,J}((\log r)^{-J-2})\right).
\end{equation}
To see this, replace $b_q$ by $q^{-\sigma}$ in
$\sum b_q\tanh(rb_q)$. This costs $O_\sigma(1)$ by boundedness of
$\tanh x+x\sech^2x$ and $b_q-q^{-\sigma}\ll q^{-3\sigma}$. The ranges $q<R^{1/2}$ and $q>R^{3/2}$
contribute $O_\sigma(R^{(1-\sigma)/2}+r R^{3(1-2\sigma)/2})$,
a power saving relative to $R^{1-\sigma}$. In the remaining interval the
prime number theorem with classical remainder and partial summation give
\[
 \int_{R^{1/2}}^{R^{3/2}}\frac{\tanh(r/y^\sigma)}{y^\sigma\log y}\diff y
 +O_\sigma\big(R^{1-\sigma}e^{-c\sqrt{\log R}}\big).
\]
Indeed the weight has logarithmic derivative $O_\sigma(1/y)$.
The substitution $x=r/y^\sigma$ turns the integral into
\[
 r^{1/d}\int_{r^{-1/2}}^{r^{1/2}}
       \frac{\tanh x\,x^{-1/\sigma}}{\log r-\log x}\diff x.
\]
Expand the denominator geometrically. The absolute logarithmic moment of order
$J+1$ is finite and extending the coefficient integrals costs a power saving.
This proves \eqref{kp}, in particular $K'(r)\to\infty$.

\head{Size and derivatives.}
Put $I(u)=ru-K(r)$. The same change of variables gives
\begin{align}
 u&\sim\frac{H_\sigma R^{1-\sigma}}{(1-\sigma)\log R},&
 I(u)&\sim\frac{H_\sigma R}{\log R},\label{asymp}\\
 r^2 K''(r)&\sim\frac{H_\sigma R}{\sigma\log R},&
 r^3 K'''(r)&\sim(1/\sigma-2)\frac{H_\sigma R}{\sigma\log R}.\label{der}
\end{align}
For $I$, integrate \eqref{kp} from a fixed point, giving $K(r)\sim\sigma ru$.
For the other two sums the kernels are $f_2(x)=x^2\sech^2x$ and
$f_3(x)=xf_2'(x)-2f_2(x)$. For either kernel $f$ the main term is
\[
 \frac{R}{\sigma\log R}\int_0^\infty f(x)x^{-1-1/\sigma}\diff x .
\]
Integration by parts gives the factor $1/\sigma-2$. The replacement of
$rb_q$ by $rq^{-\sigma}$ costs $O_\sigma(r)$ since the derivatives are bounded.
For every fixed $j\ge2$, $r^jK^{(j)}(r)\ll_{\sigma,j}R/\log R$ by the same
argument. The kernels are $O_j(x^2)$ near zero and decay exponentially at infinity.
\newpage

\section{Inverting the saddle and computing the coefficients}\label{series}
Only in this calculation write $t=\log u$ and $x=\log t$. Put $z=(\log r)/d$
with $d=\sigma/(1-\sigma)$ as in Section~\ref{saddle}. Taking logarithms of
\eqref{kp} gives, to any fixed order,
\[
 z=t-\log H_\sigma+\log z
    -\log\left(1+\sum_{j=1}^J \frac{G_j}{G_0(dz)^j}\right)
    +O_{\sigma,J}(t^{-J-1}).
\]
Here $z\sim t$. The derivative of the right side without its remainder is
$O_{\sigma,J}(1/t)$ near $t$. Successive substitution starting at
$t+x-\log H_\sigma$ therefore determines each coefficient, and the
residual bounds the error. Exponentiating $dz$ gives
\begin{equation}\label{rseries}
 r(u)=\left(\frac{ut}{H_\sigma}\right)^d
 \left\{\sum_{j=0}^J\frac{R_j(x)}{t^j}
        +O_{\sigma,J}\left(\left(\frac{x}{t}\right)^{J+1}\right)\right\}.
\end{equation}
Each $R_j$ has degree at most $j$, with $R_0=1$. Since $I'(u)=r(u)$,
integration gives the expansion for $I$ with the normalization of
\eqref{expansion}. More explicitly,
\[
 P_0=1,\qquad
 P_j=R_j-\frac{(d-j+1)P_{j-1}+P_{j-1}'}{d+1}\qquad(j\ge1).
\]
Indeed, differentiating the proposed finite expansion of $I$ reproduces
\eqref{rseries} to the indicated order. Splitting the integral at $\sqrt u$
bounds the integrated remainder.

\head{The first two corrections.}
Substituting twice in the equation for $z$ and applying the recursion yields
\begin{align*}
 P_1(x)&=d(x-\log H_\sigma)-\frac{G_1}{G_0}-\sigma,\\
 P_2(x)&=\frac{d-1}{2d}P_1(x)^2+P_1(x)+\frac{\sigma(2\sigma-1)}{2}
        -\frac1d\left(\frac{G_2}{G_0}-\frac{G_1^2}{G_0^2}\right).
\end{align*}
The argument of each polynomial in \eqref{expansion} is $\log_2 u$.
It remains to prove $\log\Phi_X(u)=-I(u)+O_\sigma(\log(2+u))$ and
the same estimate for $\log\Psi_X(u)$ uniformly in
\eqref{extended}. This error is smaller than every fixed logarithmic remainder.
For related expansions with unit-circle variables see \cite{DWZ}.

\head{Numerical evaluation.}
The coefficients in \eqref{kp} can be computed directly by differentiation,
\[
 G_j=(-1)^j\left.\frac{\mathrm d^j}{\mathrm dy^j}
 \left(\frac{2^{1+y}}{y}\,\Gamma(1-y)(1-2^{1+y})\zeta(-y)\right)\right|_{y=1/d}.
\]
Indeed $\int_0^\infty x^s\sech^2x\diff x=2^{1-s}\Gamma(1+s)(1-2^{1-s})\zeta(s)$
by the exponential series for $\Re s>1$ and continuation to $\Re s>-1$.
Integration by parts at $s=-y$ gives $y\int_0^\infty x^{-1-y}\tanh x\diff x$
for $0<y<1$.
\newpage

\section{The tilted density and the model tail}\label{local}
Give the signs the tilted law $\diff\PP_r=e^{rS-K(r)}\diff\PP$. The signs
remain independent, and $S$ has mean $u=K'(r)$ and variance $v^2=K''(r)$.
Its characteristic function $\phi_r(t)=\E_r e^{itS}$ satisfies
\[
 |\phi_r(t)|^2=\prod_{q}\big(1-\sech^2(rb_q)\sin^2(tb_q)\big).
\]
Take $Z=\max(2,r,|t|)^{1/\sigma}$ and primes in $[CZ,2CZ]$ for a sufficiently
large fixed $C$. Here $rb_q,|t|b_q\le1/4$ and
$|\sin(tb_q)|\gg_\sigma |t|Z^{-\sigma}$.
Using the prime number theorem on this block and \eqref{der} gives
\[
 |\phi_r(t)|\ll_\sigma
 \begin{cases}
 e^{-c_\sigma t^2v^2},& |t|\le\max(2,r),\\
 e^{-c_\sigma |t|^{1/\sigma}/\log(2+|t|)},& |t|>\max(2,r).
 \end{cases}
\]
By inversion the density $f_r$ exists and $\|f_r\|_\infty\ll_\sigma1/v$.

\head{Local Gaussian approximation.}
Under $\PP_r$ the sum of the third absolute centered moments is at most
\[
 2\sum_{q} b_q^3\sech^2(rb_q)
 \ll_\sigma\frac{R}{r^3\log R}
\]
as $r\to\infty$, by the prime splitting used in Section~\ref{saddle}.
Dividing by $v^3$ gives $O_\sigma(1/(rv))=o(1)$. To apply Lyapunov's
theorem, center each summand first. Choose $Q=Q(r)$ so that
\[
 \sum_{q>Q} b_q^2\sech^2(rb_q)\le v^2/r.
\]
The centered tail divided by $v$ tends to zero in mean square.
The finite sum $\sum_{q\le Q}b_q(\eps_q-\tanh(rb_q))$ has variance
$(1+o(1))v^2$ and satisfies Lyapunov's condition by the preceding
bound. Thus $(S-u)/v$ converges in distribution to a standard normal.
The standardized characteristic functions converge in $L^1$. For $|t|\le rv$
use the integrable bound $O_\sigma(e^{-c_\sigma t^2})$. The integral on
$|t|>rv$ is bounded by a constant times
$v\int_r^\infty \exp(-c_\sigma s^{1/\sigma}/\log(2+s))\diff s=o(1)$.
Fourier inversion now gives, uniformly in $x\in\mathbb R$,
\begin{equation}\label{ll}
 vf_r(u+vx)=\frac{e^{-x^2/2}}{\sqrt{2\pi}}+o(1)\qquad(r\to\infty).
\end{equation}

\head{The tail probability.}
Undoing the tilt and substituting $z=r(y-u)$, we obtain from \eqref{ll}
\begin{equation}\label{model}
 e^{I(u)}\Phi^{\rm p}(u)=\frac1r\int_0^\infty e^{-z}f_r(u+z/r)\diff z
       \sim\frac1{\sqrt{2\pi}\,rv}\qquad(r\to\infty).
\end{equation}
For bounded $r\ge0$ the left side is continuous and positive. Indeed the series has full support since
$b_q\downarrow0$, $\sum b_q=\infty$ and its tail variance tends to zero.
Finite signed sums approach any target by choosing each sign towards it.
The remaining independent tail lies in any fixed neighborhood of zero with
positive probability once the cutoff is large. Hence $e^{I(u)}\Phi^{\rm p}(u)\asymp_\sigma(1+rv)^{-1}$
for all $r\ge0$.
\newpage

\section{The local zeros in the full family}\label{zeros}
Fix a sign and let $R=r^{1/\sigma}$ as $r\to\infty$. Relative to the sign
model, the full moment acquires a factor
\[
 D_\pm(r)=\frac{\E e^{rS_\pm}}{e^{K(r)}}
  =\prod_q\frac{q+h_q}{q+1},\qquad
 h_q=\frac{e^{\mp r a_q}}{\cosh(rb_q)} .
\]
We allow the choice of sign in $h_q$ to vary with $q$ in this section.
The bounds below are uniform in all such choices.
Since $b_q-a_q=\log(1+q^{-\sigma})\gg q^{-\sigma}$, we have
\[
 h_q\ll e^{-c r/q^\sigma},\qquad
 h_q=1+O_\sigma(r^2q^{-2\sigma})\quad(q>R,\ r\ge1).
\]
The prime number theorem, on dyadic intervals below and above $R$, gives
\[
 \sum_{q\le R}\frac{h_q}{q}+\sum_{q>R}\frac{|h_q-1|}{q}
       \ll_\sigma\frac1{\log R}.
\]
Indeed the part below $\sqrt R$ is exponentially small in $\sqrt r$.
For $\sqrt R<q\le R$ the interval ending at $2^{-j}R$ costs
$O_\sigma(e^{-c2^{j\sigma}}/\log R)$, and above $R$ one sums
$O_\sigma(2^{-2j\sigma}/\log R)$. By Mertens' product theorem,
\begin{equation}\label{dprod}
 D_\pm(r)\sim\prod_{q\le R}\frac q{q+1}
 =\prod_{q\le R}\frac{1-1/q}{1-1/q^2}
 \sim\frac{\zeta(2)e^{-\gamma}}{\log R}.
\end{equation}

\head{The same saddle.}
Under the tilt proportional to $e^{rS_\pm}$, start with the tilted sign
sum of Section~\ref{local}. Independently for each $q$, replace $b_q\eps_q$
by $\mp a_q$ with probability $h_q/(q+h_q)$. This gives the exact tilted
law by the local weights. The expected absolute change is at most
\[
 \sum_q\frac{(b_q+a_q)h_q}{q+h_q}
 \ll_\sigma \sum_q q^{-1-\sigma}e^{-cr/q^\sigma}
 \ll_\sigma \frac1{r\log R}=o(v)
\]
by the same splitting and \eqref{der}. Thus $(S_\pm-u)/v$ still tends in law
to the standard normal. For a tilted factor whose two sign probabilities
are $p_+,p_-$, the squared modulus of the characteristic function is bounded above by
$1-4p_+p_-\sin^2(tb_q)$. Both probabilities are bounded below on the
prime block of Section~\ref{local}. Hence the Fourier bounds, density bound
and local limit \eqref{ll} apply unchanged. They are uniform because the
coupling and these bounds hold for every sequence of sign choices.

\head{Consequences.}
Undoing the tilt at $r=r(u)$ as in \eqref{model} gives
\begin{equation}\label{ternary}
 \begin{aligned}
 \Phi(u)&\sim\frac{D_+(r)e^{-I(u)}}{\sqrt{2\pi}\,rv}
 \sim\frac{\zeta(2)e^{-\gamma}}{\log R}\Phi^{\rm p}(u),
 & -(\log\Phi)'(u)&\sim r(u),\\
 \Psi(u)&\sim\frac{D_-(r)e^{-I(u)}}{\sqrt{2\pi}\,rv}
 \sim\frac{\zeta(2)e^{-\gamma}}{\log R}\Psi^{\rm p}(u),
 & -(\log\Psi)'(u)&\sim r(u).
 \end{aligned}
\end{equation}
For the derivative, divide the untilted density at $u$ by the tail.
For bounded $r$, positivity follows by prescribing finitely many signs as
in Section~\ref{local}, since both the remaining mean and variance tend to zero.
Thus for all $u\ge0$,
\[
 \Phi(u)\asymp_\sigma\frac{D_+(r)e^{-I(u)}}{1+rv},\qquad
 \Psi(u)\asymp_\sigma\frac{D_-(r)e^{-I(u)}}{1+rv}.
\]
For prime conductors the same derivative estimates and bounds hold
with $D_+=D_-=1$.
\newpage

\groupentry{Character averages and the proof under GRH}
\section{Short Euler products under GRH}\label{shortsec}
In Sections~\ref{shortsec}--\ref{end} write $N=\log X$, $\lambda=2\sigma-1$
and $Y=\lfloor N^{512/\lambda}\rfloor+1/2$. Work first with conductors
in $(\sqrt X,X]$, fixing the sign of $D$ or the class of $p$ modulo $4$.
Write $\av$ for this average. For a fixed sign put
\[
 x_q=\pm\chi(q),\qquad Y_\chi=\pm\centerlog,\qquad
 S_Y(x)=\sum_{q\le Y}\big(b_qx_q\mp a_q(1-x_q^2)\big).
\]
In averages over the independent variables, $S_Y$ denotes the same sum
with $x_q=X_q$. Its infinite version is $S_\pm$.
Uniformly in either family,
\begin{equation}\label{short}
 Y_\chi=S_Y(x)+O_\sigma(N^{-28}).
\end{equation}

\head{Proof.}
The local partial fraction formula gives $L'/L(s,\chi)\ll_\sigma\log(XY)$
for $\sigma-\lambda/8\le\Re s\le 2$ and $|\Im s|\le Y$.
The gap to the critical line is at least $3\lambda/8$.
Integrating horizontally from $2$
gives the same bound for the branch of $\log L$ from the Euler product.
Apply truncated Perron to $\log L(\sigma+s,\chi)$ at $Y$ with height $Y$
and abscissa $1-\sigma+1/\log Y$. Shift to $-\lambda/8$ and take the residue
at zero. This gives
\[
 \log L(\sigma,\chi)
 =\sum_{2\le n\le Y}\frac{\Lambda(n)\chi(n)}{n^\sigma\log n}
 +O_\sigma\big(Y^{-\sigma}\log^2Y+NY^{-\lambda/8}\log Y\big).
\]
For truncation, the half-integer cutoff bounds the near terms by
$O(Y^{-\sigma}\sum_{j\le 2Y}1/j)$ and the other terms by absolute convergence.
The two horizontal integrals cost $O_\sigma(NY^{-\sigma})$.
Completing the prime powers costs $O_\sigma(Y^{1/2-\sigma})$ by splitting at
$\sqrt Y$. The tail of $\sum a_q$ is $O_\sigma(Y^{1-2\sigma})$. Since $-\log(1-\chi(q)q^{-\sigma})=b_q\chi(q)+a_q\chi(q)^2$,
subtracting $m$ gives \eqref{short}. This accounts for every prime
dividing the conductor.\hfill$\square$

\head{Polynomial averages.}
For products $n=\prod_{q\le Y} q^{e_q}$ put $x_n=\prod x_q^{e_q}$.
Use the basis with $0\le e_q\le2$ in the full family, reducing $x_q^3=x_q$.
For primes take $0\le e_q\le1$ since $p>Y$ and $x_q^2=1$.
For $f=\sum c_nx_n$ write $\norm f=\sum|c_n|$. This norm is
submultiplicative in each case. For every fixed $A$, provided all indices
satisfy $\log n\le A N\log N$, we have
\begin{equation}\label{strong}
 \left|\av f(x)-\E f((X_q)_q)\right|
        \ll_{\sigma,A} e^{-0.495N}\norm f .
\end{equation}

\head{Prime conductors.}
For squarefree $n>1$, multiplying $2x_n$ by the odd-class indicator
gives, up to signs, two quadratic characters of $p$ attached to $n$
and $-n$. Both are nonprincipal with conductors $f'\le4n$.
For either character $\psi$ the explicit formula under GRH gives
\[
 \sum_{j\le y}\Lambda(j)\psi(j)\ll y^{1/2}\log^2(f'y)
       \qquad(\sqrt X\le y\le X).
\]
Removing prime powers, partial summation and division by the number of
primes in the class give $X^{-1/2}N^{O(1)}$ for each normalized sum.
The constant terms agree, proving \eqref{strong} in this case.
\newpage

\section{Averaging over fundamental discriminants}\label{discav}
We use a version of Darbar and Maiti~\cite[Lemma 1]{DM} for each sign
of $D$. For $\log n\le A N\log N$ we prove
\begin{equation}\label{avdisc}
 \sum_{\substack{1<|D|\le X\\ \operatorname{sgn}D=\delta}}\chi_D(n)
 =\frac{3X}{\pi^2}\,\ind_{n=\square}\prod_{q\mid n}\frac{q}{q+1}
       +O_A(X^{0.504}),\qquad \delta=\pm1.
\end{equation}
The main term divided by $3X/\pi^2$ is precisely the independent moment.
Removing $|D|\le\sqrt X$, normalizing by the case $n=1$ and inserting
the signs in $x_n$ gives \eqref{strong} by linearity.

\head{Separating the prime 2.}
Write $D=\delta a d$ with $d$ positive, odd and squarefree. For $a=1,4,8$
the respective conditions are $d\equiv\delta\bmod 4$, $d\equiv-\delta\bmod 4$
and no further restriction. The discriminant $1$ costs at most one term.
Write $n=2^e n_0$ with $n_0$ odd. When $e>0$ only $a=1$ contributes.
After inserting the class indicators, the variable part of each sum is
$\mu^2(d)\psi(d)$ with $\psi$ on odd integers equal to
\[
 (d/n_0)(2/d)^e\qquad\text{or}\qquad(d/n_0)(2/d)^e(-1/d),
\]
extended by zero on even integers. By the Chinese remainder theorem the
only principal terms have $n$ square and no twist by $(-1/d)$.

\head{Nonprincipal terms.}
The Dirichlet series is $L(s,\psi)/L(2s,\psi^2)$. Use truncated Perron
at a half-integer cutoff for $X/a$, with abscissa $1+1/N$ and height $X^2$.
The error is $O(N/X)$ by the half-integer spacing. Shift to
$\Re s=1/2+1/500$. The reciprocal denominator is absolutely bounded.
For a primitive nonprincipal character $\psi^*$ inducing $\psi$, put
$B=\log(8n(X^2+3))$. In this rectangle
\[
 |\log L(s,\psi^*)|\ll B^{1-1/1499}=o(N)
\]
uniformly in the allowed $n$. Indeed the local partial fraction estimate and
horizontal integration give $O(\log(8n(3+|\Im s|)))$ on $\Re s=1/2+1/1000$,
and the bound is $O(1)$ on $\Re s=2$. Apply the three-lines theorem to
$e^{w^2}\log L(w+it,\psi^*)$ at the desired height $t$.
At the new vertical line the weight of the right boundary is
$(1/1000)/(2-1/2-1/1000)=1/1499$. The Gaussian absorbs the growth
in the imaginary part of $w$, and $B\ll_A N\log N$ implies the stated
$o(N)$ estimate. The deleted Euler factors cost $e^{o(N)}$ since,
with $b=\log(2n)+2$,
\[
 \sum_{q\mid 2n}q^{-1/2}
 \le\sum_{j\le b}j^{-1/2}+\frac{\log(2n)}{\sqrt b\log b}
 \ll\sqrt b=o(N).
\]
The vertical integral is $\ll_A X^{1/2+1/500}e^{o(N)}\log X$.
The factor $1/s$ makes the horizontal integrals
$\ll_A X^{-1}e^{o(N)}$. Together these estimates suffice for
\eqref{avdisc}.

\head{Principal terms.}
For $y=X/a$, expanding $\mu^2$ gives
\[
 \sum_{\substack{d\le y\\(d,2n_0)=1}}\mu^2(d)
 =\frac{4y}{\pi^2}\prod_{q\mid n_0}\frac q{q+1}
 +O\left(\sqrt y\log(2y)\prod_{q\mid2n_0}(1+q^{-1/2})\right).
\]
Indeed, in the coprime count up to $v$ use inclusion--exclusion with
error $\ll\sum_{b\mid 2n_0}\mu^2(b)\min(1,v/b)$, then put $v=y/j^2$
and sum over $j\le\sqrt y$. Extending the main square-divisor sum to
infinity costs $O(\sqrt y)$. The three classes contribute
$2,1/2,1/2$ in units of $X/\pi^2$ times the odd local factors when $n$ is
an odd square. For an even square only the first remains, giving the local
factor $2/3$. This proves \eqref{avdisc}.\hfill$\square$
\newpage

\section{Extending the range of complex moments}\label{complexsec}
\head{The single cutoff estimate.}
Suppose the whole exponential $e^{sS_Y}$ is expanded at once. Take
$l=\lfloor\delta N/\log N\rfloor$ and $L=C N^{1-\sigma}/\log N$.
The part of $S_Y$ below $N$ is $O_\sigma(N^{1-\sigma}/\log N)$ in absolute
value. The remaining linear part has variance $O_\sigma(N^{1-2\sigma}/\log N)$.
The correction from all $a_q$ is $O_\sigma(1)$. Pairing the terms above $N$
in the $2l$-th moment and taking $C$ large gives
$\E(S_Y/L)^{2l}\le e^{-20l}$. Moreover
\[
 \log\norm{(S_Y/L)^{2l}}
 \le 2l\log\big(\textstyle\sum_{q\le Y}(b_q+2a_q)/L\big)
 \le (2\delta(512/\lambda-1)(1-\sigma)+o(1))N.
\]
Take $\delta$ small in terms of $\sigma$ so \eqref{strong} transfers this
bound on the moment. On $|S_Y|\le L$ the Taylor remainder at degree
$2l-1$ is exponentially small in $l$ if $|s|L\le l/10$. The polynomial
has norm at most $e^{l/10}\max(1,\norm{S_Y}/L)^{2l}$, so its mean transfers
by \eqref{strong}. For $|S_Y|>L$ the same bound with $|S_Y|$ in place of
$\norm{S_Y}$ makes its mean contribution exponentially small on both sides.
For the random exponential on this set use Cauchy--Schwarz and
$K(2|s|)+2m|s|\le l$, shrinking the radius by a constant if necessary by
\eqref{asymp}. Thus for $|s|\le c_\sigma l/L$ with $l/L\asymp N^\sigma$,
\[
 \av[\ind_{\{|S_Y|\le L\}}e^{sS_Y}]
 =\E e^{sS_Y}+O_\sigma(e^{-c_\sigma l}),\qquad
 \pr(|S_Y|>L)\ll_\sigma e^{-c_\sigma l}.
\]
Here $\pr$ uses the restricted family. On its exceptional set we have
only estimated the polynomial. We retain this distinction in the
larger range below.

\head{Parameters for the larger range.}
Set
\[
 k=\left\lfloor\frac{\lambda N}{6}\right\rfloor,\qquad
 z=k\log k,\qquad T=\sqrt\lambda\, z^\sigma .
\]
Then $T\asymp_\sigma\errscale$ and $0.495N\ge 2.97k/\lambda$.

\begin{lemma}\label{complex}
There is a set $\cG$ in the restricted family with $\av\ind_{\cG^c}\ll_\sigma e^{-0.21k}$
such that for $s=r+it$, $0\le r\le0.195T$ and $|t|\le0.04T$,
\begin{equation}\label{moment}
 \av[\ind_\cG e^{sY_\chi}]=\E e^{sS_\pm}+O_\sigma(N^{-20}\E e^{rS_\pm}).
\end{equation}
\end{lemma}
In this rectangle $|s|\le0.2T$. The set $\cG$ will be independent of $s$.

\head{Blocks.}
Write $S_Y=S_z+W$ where $W=\sum_{j\ge0}W_j$
uses the successive blocks $e^{7j/\lambda}z<q\le\min(e^{7(j+1)/\lambda}z,Y)$,
with $O_\sigma(\log N)$ nonempty blocks. All sums use just these blocks. With $\beta=7(1-\sigma)/\lambda$, write $V_j=\sum_{q\ {\rm in\ block}\ j} b_q^2$.
Uniformly by the prime number theorem,
\begin{equation}\label{blocks}
 \norm{W_j}\le\frac{7.1 k}{T}e^{\beta(j+1)},\qquad
 V_j\le\frac{1.005k}{T^2}e^{-7j}.
\end{equation}
Indeed in the integral for the first sum use $\log q\ge\log z$,
$z/\log z\sim k$, and $(1-e^{-\beta})/\beta\le(1+\beta/2)^{-1}\le\sqrt\lambda$.
For $V_j$ integrate $y^{-2\sigma}/\log z$ to infinity. The correction
has coefficient norm at most $2\sum_{q\ {\rm in\ block}\ j}a_q\ll_\sigma V_j$,
absorbed in the first estimate. Set
\[
 d_j=\frac{2k e^{-3j}}{3 T},\quad
 \cB=\bigcap_j\{|W_j|\le d_j\},\quad A_s=\frac{e^{sS_z}}{\E e^{rS_z}}.
\]
The reduced exponents at $q\le z$ are at most two. Beyond $z$ each
factor $W_j$ has degree at most two and every product used below
contains $O(k)$ such factors, including in $A_r|\mathcal P|^2$ of
Section~\ref{weighted}. Complex conjugation affects only coefficients.
Thus each monomial satisfies
$\log n\le2\sum_{q\le z}\log q+O(k\log Y)\ll_\sigma N\log N$
as required in \eqref{strong}.
\newpage

\section{Local factors and the exceptional set}\label{localfactors}
\head{Small primes.}
The variables attached to $q\le z$ occur only in $A_s$. For a prime
conductor the coefficients in the normalized local factor are
$\cosh(sb_q)/\cosh(rb_q)$ and $\sinh(sb_q)/\cosh(rb_q)$, each of modulus
at most one. To include all discriminants, put $h_s=e^{\mp s a_q}$. The
local factor is now
\[
 \frac{h_s+x_q\sinh(sb_q)+x_q^2(\cosh(sb_q)-h_s)}
 {(q\cosh(rb_q)+h_r)/(q+1)}.
\]
At $s=r$ the sum of absolute values in the numerator is
$e^{rb_q}+2(h_r-\cosh(rb_q))_+$. Since $\log\cosh b_q=a_q$,
convexity gives $h_r\le\cosh(rb_q)$ for $r\ge1$. For $0\le r\le1$ the
excess is $O_\sigma(a_q)$. For complex $s$ it suffices to use
$|h_s|\le e^{rb_q}\le2\cosh(rb_q)$ and to bound both hyperbolic
functions by $\cosh(rb_q)$. Multiplying and using $\pi(z)\sim k$,
$\sum a_q<\infty$ and $\sum_{q\le z}1/q=o(k)$ gives
\begin{equation}\label{anorm}
 |A_s|=A_r,\qquad
 \norm{A_r}\le e^{0.70k},\qquad
 \norm{A_s}\le e^{1.80k}.
\end{equation}
The separate real bound is important when estimating the second moment
of the truncated polynomial.

\head{Large primes.}
For $l=\lfloor2k/(9(j+1))\rfloor$, the $2l$-th moment of
$\sum_{q\ {\rm in\ block}\ j}b_q X_q$ is at most
$(2l)!V_j^l/(2^l l!)$ by pairing, since odd moments vanish and even
moments are at most one. The remaining part of $W_j$ is $O_\sigma(V_j)$
pointwise. Since $V_j/d_j\ll_\sigma T^{-1}e^{-4j}=o(1)$ uniformly,
Minkowski's inequality, \eqref{blocks} and Stirling's bound give
\[
 \E(W_j/d_j)^{2l}
 \le 2\left(\frac{1.01 e^{-j}}{e(j+1)}\right)^l\le e^{-0.219k}.
\]
Indeed $V_j/\sqrt{l k e^{-7j}/T^2}\ll_\sigma
\sqrt{j+1}\,e^{-7j/2}/T=o(1)$, allowing $1.005$ to be replaced by $1.01$.
Here $(2/9)(1-\log 1.01)>0.219$ and the rounding loss is $O_\sigma(\log N)$.
Moreover
\[
 \norm{(W_j/d_j)^{2l}}\le(10.65e^{3j+\beta(j+1)})^{2l}
                  \le\exp\big(\tfrac49(\beta+3)k\big).
\]
Use \eqref{strong} with and without $A_r$. Since $\beta=3.5(1/\lambda-1)$,
$0.70+\tfrac49(\beta+3)<2.97/\lambda-0.9$. Independence in the model and
a union bound give, for $\mathcal E=\E,\av$,
\begin{equation}\label{bad}
 \mathcal E[(1+A_r)\ind_{\cB^c}]\ll_\sigma e^{-0.21k},
 \qquad \mathcal E A_r=1+O_\sigma(e^{-2k}).
\end{equation}
Thus the same exceptional set works before and after weighting by the
small primes, for either family.
\newpage

\section{Weighted truncation of the exponential}\label{weighted}
To prove Lemma~\ref{complex}, we compare the exponential on $\cB$ with a polynomial whose
expectation transfers by \eqref{strong}. We use the weighted truncation
in \cite{DW}.
\head{A polynomial of weighted degree.}
Put
\[
 \mathcal P=\sum_{\sum (j+1)\nu_j\le0.42 k}
        \prod_j\frac{(sW_j)^{\nu_j}}{\nu_j!}
 \quad(\nu_j\ge0\ \text{integers}),\qquad \rho=e^{-\beta}/5.
\]
Insert $e^{\sum(j+1)\nu_j}$ in the omitted terms, and
$\rho^{\sum(j+1)\nu_j}$ in the retained terms. On $\cB$ the geometric sums give
\begin{align*}
 |e^{sW}-\mathcal P|&\le\exp\left(-0.42k+|s|\sum_j e^{j+1}d_j\right)
 \le\exp\left[\left(-0.42+\frac{2e}{15(1-e^{-2})}\right)k\right]
 \le e^{-k/2000},\\
 \norm{\mathcal P}&\le\rho^{-0.42k}\exp\left(|s|\sum_j\rho^{j+1}\norm{W_j}\right)
 \le\exp\left[\left(0.42(\log5+\beta)+0.355\right)k\right].
\end{align*}
The coefficient bound is global. Combining it with \eqref{anorm} gives
\[
 \norm{A_r|\mathcal P|^2}\le e^{2.94k/\lambda},\qquad
 \norm{A_s\mathcal P}\le e^{2.94k/\lambda}.
\]
Indeed $0.42\log 5+0.355=1.0309639\ldots$ and
$0.42\beta=1.47(1/\lambda-1)$. Thus the two logarithms divided by
$k$ are at most
\[
 0.70+2(1.031+0.42\beta)<2.94/\lambda,\qquad
 1.80+1.031+0.42\beta<2.94/\lambda .
\]
Both are below the saving $0.495N/k\ge2.97/\lambda$ in \eqref{strong}.

\head{Second moments.}
For real $y$, $\E e^{y X_q}\le\cosh y\le e^{y^2/2}$.
The corrections involving $a_q$ above $z$ cost at most
$\exp(O_\sigma(|s|\sum_j V_j))=e^{o(k)}$. Using
$e^{|y|}\le e^y+e^{-y}$ once in each block gives
\[
 \E[A_r|\mathcal P|^2]\le\E e^{2|s|\sum_j|W_j|}
 \le \exp(2|s|^2\textstyle\sum_j V_j+o(k))\le e^{0.082k}.
\]
The same random bound holds for the exact exponential. The arithmetic
second moment of the polynomial differs by $O_\sigma(e^{-0.03k/\lambda})$
by \eqref{strong}. This error also bounds the difference between the means of
$A_s\mathcal P$. Thus Cauchy--Schwarz and \eqref{bad} bound
$\mathcal E[\ind_{\cB^c}|A_s\mathcal P|]$ by $O_\sigma(e^{-0.06k})$, also valid for
the random exact exponential. Restoring the polynomial gives
\[
 \av[\ind_{\cB}A_se^{sW}]=\av[A_s\mathcal P]+O_\sigma(e^{-k/2000})
                        =\E[A_se^{sW}]+O_\sigma(e^{-k/2000}).
\]

\head{Restoring the Euler product.}
By Jensen's inequality,
\[
 \E e^{rS_\pm}/\E e^{rS_z}
 \ge\exp\left(-r\sum_{q>z}\frac{a_q}{q+1}\right)=1+o(1).
\]
Multiply the comparison by $\E e^{rS_z}$.
Completing the random product costs
 $O_\sigma((|s|+|s|^2)Y^{1-2\sigma}\E e^{rS_\pm})$ by the local expansion above $Y$. Apply \eqref{short} on
$\cG=\{x\in\cB\}$, at cost $O_\sigma(|s|N^{-28}\E e^{rS_\pm})$ by the
real moment just evaluated. This proves \eqref{moment}.\hfill$\square$
\newpage

\section{The endpoint and removal of the tilt}\label{end}
Recall $T=\sqrt\lambda\,z^\sigma$ and $z\sim(\lambda/6)\log X\log_2 X$.
For fixed $c>0$, \eqref{asymp} gives
\[
 K'(cT)\sim\frac{H_\sigma}{1-\sigma}
 (c\sqrt\lambda)^{(1-\sigma)/\sigma}
 \left(\frac{\lambda}{6}\right)^{1-\sigma}\threshold .
\]
By monotonicity, $r=(0.194+o(1))T$ at the endpoint of \eqref{extended},
even after any bounded shift. Thus $r\le0.195T$ throughout the range.
Using \eqref{asymp} again and the monotonicity of $I$ gives
\begin{equation}\label{outer}
 \frac{I(u)}{k}\le\frac{I(K'(0.195T))}{k}
 =H_\sigma(0.195\sqrt\lambda)^{1/\sigma}+o(1)
 \le0.195+o(1).
\end{equation}
Indeed the density $\sech^2x$ on $x>0$ has distribution function
$\tanh x\le\min(x,1)$. Integrating the decreasing function $x^{1-1/\sigma}$
gives $H_\sigma\le\int_0^1x^{1-1/\sigma}\diff x=\sigma/\lambda$. Consequently
\[
 H_\sigma(0.195\sqrt\lambda)^{1/\sigma}
 \le 0.195\,\sigma\lambda^{-\lambda/(1+\lambda)}\le0.195
\]
since $\log(1+\lambda)-\lambda\log\lambda/(1+\lambda)\le\log 2$ for
$0<\lambda\le1$.

\head{Proof of Theorem~\ref{strongthm}.}
We prove the estimates for $\Phi_X$.
Reversing the sign in $Y_\chi$ and using $S_-$ gives the proof for $\Psi_X$.
Tilt the restricted arithmetic measure by $\ind_\cG e^{rY_\chi}$ and the
model by $e^{rS_+}$, normalizing both to probability measures. In either
family write $D_+(r)=e^{-K(r)}\E e^{rS_+}$, equal to one in the prime
case. Lemma~\ref{complex} gives the normalizing constants with relative
error $O_\sigma(N^{-20})$, so the characteristic functions differ by
$O_\sigma(N^{-20})$ for $|t|\le0.04T$. Write $\Psi_X^{[r]},\Psi^{[r]}$ for their distribution
functions. The first absolute moments are $O_\sigma(Y)$ by \eqref{short}
and Section~\ref{zeros}. Splitting Esseen's integral at $Y^{-2}$ and
using the density bound $O_\sigma(1/v)$ gives
\begin{equation}\label{ess}
 \|\Psi_X^{[r]}-\Psi^{[r]}\|_\infty\ll_\sigma
 Y^{-1}+N^{-20}\log(TY^2)+\frac1{Tv}\ll_\sigma\frac1{Tv}.
\end{equation}
The function $e^{-r(y-u)}\ind_{y>u}$ has variation at most two.
Removing the tilt gives
\[
 \av[\ind_{\cG}\ind_{Y_\chi>u}]
 = \Phi(u)+O_\sigma\left(\frac{D_+(r)e^{-I(u)}}{Tv}\right).
\]
By Section~\ref{zeros} the relative error is $O_\sigma((1+r)/T)$.

\head{Lower bound at the endpoint.}
For bounded $r$ the relative error tends to zero. For $r\to\infty$,
let $C_0/(Tv)$ bound the left side of \eqref{ess}. For each fixed
$H>0$, the uniform local limit in Sections~\ref{local} and~\ref{zeros}
applies throughout $(u,u+H/r]$ since $rv\to\infty$. Hence
\[
 \Psi_X^{[r]}(u+H/r)-\Psi_X^{[r]}(u)
 \ge \frac1{rv}\left(\frac{H+o(1)}{\sqrt{2\pi}}-2C_0\frac rT\right).
\]
Fix $H>4\sqrt{2\pi}\cdot0.195 C_0$. Since $r/T\le0.195$, the
parenthesis is bounded below by a positive constant. On this interval
$e^{-r(y-u)}\ge e^{-H}$. Restoring the normalization gives the
lower bound $\gg_\sigma D_+(r)e^{-I(u)}/(rv)$ even at the endpoint.

By \eqref{outer} and \eqref{dprod}, $\Phi(u)\ge e^{-0.20k}$ for large $X$.
The discarded fraction $O_\sigma(e^{-0.21k}+X^{-1/2})$ is $o(\Phi(u)/T)$.
This proves \eqref{strongrel} and \eqref{equiv}. The two signs of $D$
or the prime classes may be pooled. Finally
\[
 \log \Phi_X(u)=-I(u)+\log D_+(r)-\log(1+rv)+O_\sigma(1)
              =-I(u)+O_\sigma(\log(2+u))
\]
by \eqref{der}, \eqref{rseries} and \eqref{dprod}. This proves
Theorem~\ref{logthm} by Section~\ref{series}.\hfill$\square$
\newpage

\section{Proof of the discrepancy theorem}\label{cdfproof}
Here $\sigma_0\le\sigma\le1$ with $\sigma_0>1/2$ fixed.
We compare the logarithms with either sign. A fixed exponential weight
will give the decay in $x$ on the right of \eqref{cdfweight}.
Throughout this section implied constants may depend on $\sigma_0$ and
the chosen weight.

\head{Moments with a fixed real part.}
Write $Z_\chi=\pm\log L(\sigma,\chi)$ and $Z=\pm\log\mathcal L$, with
matching signs and the local laws of Section~\ref{cdfintro}. Take
$N=\log X$, $\lambda=2\sigma-1$, and
\[
 k=\lfloor\lambda N/6\rfloor,\qquad
 z=k\log k,\qquad T=\sqrt\lambda\,z^\sigma\asymp_{\sigma_0}\errscale .
\]
Let $\av$ now average over the entire chosen family, including the
conductors up to $\sqrt X$. For fixed $A\ge0$ and $|t|\le0.04T$ we claim
\begin{equation}\label{fixedmom}
 \av e^{(A+it)Z_\chi}=\E e^{(A+it)Z}+O(N^{-20}).
\end{equation}

First restrict to conductors above $\sqrt X$. In Lemma~\ref{complex}
take $r=A$ and restore the shift $\pm m$. All fixed exponential moments
of $Z$ are bounded above and away from zero uniformly, since the logarithm
of each local moment is $O_A(q^{-2\sigma_0})$. We check uniformity of the
block argument for this fixed real part up to $\sigma=1$.
This step uses neither the single cutoff example nor the
large-deviation asymptotics for fixed $\sigma<1$.

With $Y=\lfloor N^{512/\lambda}\rfloor+1/2$, the starting abscissa in
Section~\ref{shortsec} is $1-\sigma+1/\log Y$. The terms in Perron's error
outside $[Y/2,2Y]$ cost $O(Y^{-\sigma}\log Y)$ by
$\sum_{n\ge1}n^{-1-1/\log Y}\ll\log Y$. The shifted contour stays at
least $3(2\sigma_0-1)/8$ from the critical line. In \eqref{strong}
the indices satisfy $\log n\ll_{\sigma_0}N\log N$.

Use the block construction following Lemma~\ref{complex}. For
$\beta=7(1-\sigma)/\lambda$ the integral in the first estimate of
\eqref{blocks} uses
\[
 \int_0^1 e^{-\beta v}\diff v =
 \begin{cases}
 (1-e^{-\beta})/\beta,&\sigma<1,\\
 1,&\sigma=1.
 \end{cases}
\]
Thus there is no loss as $\sigma$ tends to one. The block ratios $e^{7/\lambda}$ are
bounded in terms of $\sigma_0$. The prime number theorem applies
uniformly to the complete blocks, which also bound the last partial
block. The quadratic correction has norm $O(V_j)$ in both models.
Thus \eqref{blocks} holds with the same constants, with $\beta=0$ at one.
The estimates in Sections~\ref{localfactors} and \ref{weighted} use
$O_{\sigma_0}(\log N)$ blocks and retain the gap between $2.94k/\lambda$
and $0.495N\ge2.97k/\lambda$. This proves \eqref{fixedmom} on the good set
with the restricted normalization.

\head{Restoring the omitted characters.}
Under GRH the three-lines argument of Section~\ref{discav}, now between
$\Re s=(\sigma_0+1/2)/2$ and $2$, gives
\[
 \max_{\operatorname{cond}(\chi)\le X}|\log L(\sigma,\chi)|
       \ll_{\sigma_0}N^{1-\delta}
       \qquad\left(\delta=\frac{\sigma_0-1/2}{7/2-\sigma_0}>0\right)
\]
over primitive nonprincipal quadratic characters. The excluded proportion
is $O(e^{-0.21k}+X^{-1/2})$. Even after multiplication by
$\exp(O_A(N^{1-\delta}))$ it is $o(N^{-20})$. Restoring these terms and
the full normalization proves \eqref{fixedmom}. This use of a fixed
$A$ explains why we retain $\ind_{\cG}$ in \eqref{moment} for growing
$r$. The same argument applies
in each prescribed sign or residue class. Since the model law is common
to the two parts of either family, averaging with their actual proportions
also proves \eqref{fixedmom} for the union.
\newpage

\head{Fourier smoothing.}
Weight the two laws by $e^{AZ_\chi}$ and $e^{AZ}$ and divide by their
respective means. Write $\Psi_X^{[A]}$ and $\Psi^{[A]}$ for the resulting distribution
functions. By \eqref{fixedmom} their characteristic functions differ by
$O(N^{-20})$ on $|t|\le0.04T$. The model still has independent factors.
If $p_+$ and $p_-$ are the tilted probabilities of the two nonzero signs
at $q$, the squared modulus of the local characteristic function is at most
$1-4p_+p_-\sin^2(tb_q)$. Both probabilities are bounded below.
For $|t|\ge2$ take primes between $C|t|^{1/\sigma}$ and
$2C|t|^{1/\sigma}$, with $C$ sufficiently large in terms of $\sigma_0$.
On this block $|t|b_q$ stays in a compact subinterval of $(0,\pi/2)$.
The prime number theorem therefore gives
\begin{equation}\label{cdffourier}
 \left|\frac{\E e^{(A+it)Z}}{\E e^{AZ}}\right|
 \ll \exp\left(-c\,\frac{|t|^{1/\sigma}}{\log(2+|t|)}\right).
\end{equation}
In particular $\Psi^{[A]}$ has a smooth density with bounded derivatives.
Let $\widehat\Psi_X^{[A]},\widehat\Psi^{[A]}$ denote the tilted characteristic
functions. The first absolute moments are $O(N)$ by the preceding page
and the fixed model moments. Thus $|e^{ity}-1|\le |ty|$ gives
$|\widehat\Psi_X^{[A]}(t)-\widehat\Psi^{[A]}(t)|\ll N|t|$ near zero. By Esseen's
smoothing inequality, splitting the integral at $N^{-4}$, we get
\begin{align*}
 \|\Psi_X^{[A]}-\Psi^{[A]}\|_\infty
 &\ll \int_0^{0.04T}
       \frac{|\widehat\Psi_X^{[A]}(t)-\widehat\Psi^{[A]}(t)|}{t}\diff t
       +\frac{\|(\Psi^{[A]})'\|_\infty}{T}\\
 &\ll N^{-3}+N^{-20}\log(TN^4)+T^{-1}\ll T^{-1}.
\end{align*}

\head{Removing the weight.}
For $x\ge1$ use the plus sign and the upper tail $Z_\chi>\log x$.
For $0<x<1$ use the minus sign and $Z_\chi\ge-\log x$.
Put $u=|\log x|$ and let $H(y)$ be $e^{-A(y-u)}$ times the corresponding
indicator of $y>u$ or $y\ge u$. This function has total variation at most
two. The arithmetic probability in question is
\[
 e^{-Au}\,\av[e^{AZ_\chi}]\int H\diff \Psi_X^{[A]} .
\]
Use the same identity in the model. The two integrals differ by
$O(T^{-1})$ by the distribution bound, also for a closed endpoint by
taking left limits. The normalizations differ by $O(N^{-20})$ by
\eqref{fixedmom}. This proves \eqref{cdfbound} and \eqref{cdfweight}.

\head{Short intervals.}
Let $g$ be the density of $\log\mathcal L$. Applying \eqref{cdffourier}
with $A=3$ to both signs shows that $e^{\pm3y}g(y)$ and their first
derivatives are bounded. Thus $|g(y)|+|g'(y)|\ll e^{-3|y|}$ and
\[
 \widetilde\Psi'(x)=\frac{g(\log x)}x,\qquad
 \widetilde\Psi''(x)=\frac{g'(\log x)-g(\log x)}{x^2}\ll1 .
\]
Apply \eqref{cdfbound} at both endpoints and use Taylor's
formula to obtain \eqref{cdflocal}.

\head{Strict positivity.}
Split the primes by the parity of their index. Each half has a continuous
density by the same block argument. In each half $\sum b_q=\infty$ even
at $\sigma=1$, whereas $\sum(a_q+b_q^2)<\infty$. Prescribe finitely
many nonzero signs to approximate a given target after subtracting the
sum of the $a_q$ in that half. This is possible by the greedy choice in
Section~\ref{local}, and each prescription has positive probability.
The remaining tail tends to zero in mean square, so each half has full
support. Convolving one density, which is positive on some open interval,
with the other law therefore gives a positive density everywhere.
This proves Theorem~\ref{cdfthm}.\hfill$\square$

\head{The full family at one.}
In this special case \eqref{cdfweight} also follows from
\cite[Theorems~1.1--1.2 and Corollary~1.4]{DW} and GRH.
In their tail range $1\le\tau\le\log_2 X+\log_3 X-12$ the model tails
times $\tau^Ae^\tau$ are bounded. Beyond it both tails are
$\ll X^{-c}$ for some $c>0$ by monotonicity. This absorbs $\tau^A$
up to $\tau=\exp(N^{1-\delta/2})$, with $\delta$ as above. Farther out
the arithmetic tails vanish by the GRH bound for $|\log L|$,
and the model has finite moments of both signs of every order.
Use the unweighted estimate on the remaining compact interval.
\newpage

\section{The two model laws and short intervals}\label{cdfapps}
The following formulas give $\widetilde\Psi(x)$ in Theorem~\ref{cdfthm} directly for
$\sigma_0\le\sigma\le1$. Write $m=\tfrac12\log\zeta(2\sigma)$,
$b_q=\atanh(q^{-\sigma})$ and $a_q=-\tfrac12\log(1-q^{-2\sigma})$.

\head{Prime conductors.}
In this case $\log\mathcal L-m$ is a sum of independent symmetric signs
times $b_q$. For $x>0$, Fourier inversion gives
\[
 \widetilde\Psi(x)=\frac12+\frac1\pi\int_0^\infty
 \frac{\sin(t(\log x-m))}{t}
 \prod_q\cos(tb_q)\diff t .
\]
In particular $\widetilde\Psi(e^m)=1/2$. Hence in each odd prime class modulo $4$,
\[
 \pr\big(L(\sigma,\chi_p)\le\sqrt{\zeta(2\sigma)}\big)
 =\tfrac12+O_{\sigma_0}\big((\log X\log_2 X)^{-\sigma}\big).
\]

\head{Fundamental discriminants.}
The centered local logarithm equals $-a_q$ at a zero and $\pm b_q$
otherwise. The corresponding formula is
\[
 \widetilde\Psi(x)=\frac12-\frac1\pi\int_0^\infty
 \Im\left(e^{-it(\log x-m)}
 \prod_q\frac{q\cos(tb_q)+e^{-ita_q}}{q+1}\right)\frac{\diff t}{t}.
\]
Both integrals converge absolutely by the first moment at zero and
\eqref{cdffourier} at infinity.
\head{A strict difference at the prime median.}
In the full model put $V=\sum_q b_q X_q$. It is symmetric and
$\log\mathcal L-m=V-\sum_{X_q=0}a_q$. The event $V\le0$ contributes
$1/2$ to $\widetilde\Psi(e^m)$. When $X_2=0$ the additional event $0<V\le a_2$
also contributes. By independence,
\[
 {\color{blueink}\displaystyle \widetilde\Psi(e^m)-\frac12
 \ \ge\ \frac13\,\PP\left(0<\sum_{q>2} b_q X_q\le a_2\right)>0.}
\]
The density and support argument of Section~\ref{cdfproof} applies
to $V$ with or without its first term. Consequently the two arithmetic
proportions at $e^m$ have distinct limits for every fixed $\sigma$.

\head{Intervals and integrated error.}
By subtracting the two distribution functions at the endpoints of an
interval $I$, taking left limits where necessary, we obtain
\[
 \sup_{I\subset(0,\infty)\ {\rm interval}}
 \left|\pr\big(L(\sigma,\chi)\in I\big)-\PP(\mathcal L\in I)\right|
 \ll_{\sigma_0}\frac1{\errscale}.
\]
Integrating \eqref{cdfweight} with $A=2$ gives the same upper bound for
$\int_0^\infty|\widetilde\Psi_X(x)-\widetilde\Psi(x)|\diff x$.

\head{Relative asymptotics in short intervals.}
The density $\widetilde\Psi'(x)$ is jointly continuous in $\sigma$ and $x>0$.
Indeed the common variables $X_q$ give mean-square convergence of the
logarithms uniformly in $\sigma$ by $\sum_q q^{-2\sigma_0}<\infty$.
Apply dominated convergence in Fourier inversion using \eqref{cdffourier}.
Thus $\widetilde\Psi'(x)$ has a positive minimum on
$[\sigma_0,1]\times[a,b]$ for $0<a<b<\infty$. By \eqref{cdflocal},
uniformly for $a\le x\le b$,
\[
 {\color{blueink}\displaystyle
 \frac{\pr(x<L(\sigma,\chi)\le x+h)}{h\widetilde\Psi'(x)}
 =1+O_{\sigma_0,a,b}\left(h+\frac1{h\errscale}\right).}
\]
In particular the ratio tends to one if $h\to0$ and $h\errscale\to\infty$.
\newpage

\groupentry{Prime conductors at one}
\section{The saddle point at \texorpdfstring{$s=1$}{s = 1}}\label{onesaddle}
In Sections~\ref{onesaddle}--\ref{oneproof} take $\sigma=1$ and restrict
to prime conductors. In the notation of Section~\ref{modelsec},
\[
 b_q=\atanh(1/q),\qquad m=\tfrac12\log\zeta(2),\qquad
 \log\mathcal L_1=m+S,\quad K(r)=\sum_q\log\cosh(rb_q).
\]
Almost sure convergence follows from $\sum_q b_q^2<\infty$.
For $\tau\ge2$ set $u=\gamma+\log\tau-m$ and solve $K'(r)=u$.
The solution is positive and unique since $K'(0)=0$, $K''(r)>0$ and
$K'(r)$ increases to $\sum_q b_q=\infty$. Now $\Phi_1(\tau)=\PP(S>u)$.

\head{Expansion of the derivative.}
Write $L=\log r$ for $r>1$ and put
\[
 B_j=\int_0^\infty\big(\tanh v-\ind_{v>1}\big)(\log v)^j\,\frac{\diff v}{v}.
\]
For fixed $J\ge0$, as $r\to\infty$,
\begin{equation}\label{oneKP}
 m+K'(r)=\gamma+\log L+\sum_{j=0}^J\frac{B_j}{L^{j+1}}
             +O_J(L^{-J-2}),\qquad K''(r)\sim\frac1{rL}.
\end{equation}
Indeed $m+\sum_{q\le r}b_q=\sum_{q\le r}-\log(1-1/q)+O(1/r)$.
Mertens' product formula with the prime number theorem remainder evaluates
this as $\gamma+\log L+O_J(L^{-J-2})$. In the correction
$\sum_q b_q(\tanh(rb_q)-\ind_{q\le r})$ the terms below $\sqrt r$ are
exponentially small in $\sqrt r$. Above $\sqrt r$ replacing $b_q$ by $1/q$
costs $O(\sum_{q>\sqrt r}q^{-3})=O(1/r)$ by bounded differentiation.
The terms above $r^{3/2}$ cost $O(r^{-1/2})$. Partial summation on the two
sides of $r$ and $v=r/t$ give
\[
 \int_{r^{-1/2}}^{r^{1/2}}
 \frac{\tanh v-\ind_{v>1}}{L-\log v}\,\frac{\diff v}{v}
 +O_J(L^{-J-2}).
\]
The prime number theorem error is admissible since on this interval of
primes the weight is $O(1/t)$ with derivative $O(1/t^2)$ on each side.
Expand the denominator geometrically and use the finite absolute
logarithmic moments. The same substitution in $\sum b_q^2\sech^2(rb_q)$
gives the factor $\int_0^\infty\sech^2 v\diff v=1$ in \eqref{oneKP}.

\head{Inversion.}
From \eqref{oneKP},
$\tau=L\exp(\sum_{j=0}^J B_j/L^{j+1}+O_J(L^{-J-2}))$.
The derivative of the truncated expression is $1+O_J(L^{-2})$, so
successive substitution gives, to any fixed order,
\[
 r=e^{\tau-B_0}\left(\sum_{j=0}^J\frac{\rho_j}{\tau^j}
                         +O_J(\tau^{-J-1})\right),\qquad \rho_0=1.
\]
With $I(u)=ru-K(r)$, differentiation in $\tau$ gives
$\mathrm dI/\mathrm d\tau=r/\tau$. Integration by parts gives
\begin{equation}\label{oneI}
 I(u)=\frac{e^{\tau-B_0}}{\tau}
 \left(\sum_{j=0}^J\frac{\beta_j}{\tau^j}+O_J(\tau^{-J-1})\right),
 \quad \beta_0=1,\qquad \beta_j=\rho_j+j\beta_{j-1}\quad(j\ge1).
\end{equation}
The integrated error has the indicated order by splitting at $\tau/2$.
\newpage
\section{Complex moments for prime conductors at one}\label{onemom}
Let $N=\log X$ and restrict initially to $\sqrt X<p\le X$ in either fixed
odd class modulo $4$. We use the sign model and the proof of
Lemma~\ref{complex}, with the following parameters in place of those in
Section~\ref{complexsec},
\[
 Y=\lfloor N^{512}\rfloor+\tfrac12,\qquad
 k=\lfloor 3N/16\rfloor,\qquad z=k\log k,\qquad T=z .
\]
For either sign set $Y_\chi=\pm(\log L(1,\chi_p)-m)$. For $s=r+it$ with
$0\le r\le0.195z$ and $|t|\le0.04z$ we claim
\begin{equation}\label{oneMom}
 \av[\ind_{\cG}e^{sY_\chi}]
   =\E e^{sS}+O(N^{-20}e^{K(r)}),\qquad
 \av\ind_{\cG^c}\ll e^{-0.21k},
\end{equation}
where $\cG$ is independent of $s$. We verify the estimates affected by
the new choice of $k$.

\head{Character averages and blocks.}
The contour in Section~\ref{shortsec} starts at $1/\log Y$ and moves to
$-1/8$. The Perron error is $O(Y^{-1}\log^2Y+NY^{-1/8}\log Y)$.
Completing the prime powers costs $O(Y^{-1/2})$, so \eqref{short} holds.
The prime estimate \eqref{strong} now saves $e^{-0.495N}\le e^{-2.64k}$
on every polynomial used below, since its indices still have
$\log n\ll N\log N$.

Use the blocks $e^{7j}z<q\le\min(e^{7(j+1)}z,Y)$ from
Section~\ref{complexsec}. Summing $b_q$ and $b_q^2$ over each block gives
\[
 \norm{W_j}\le 7.1 k/z,\qquad V_j\le 1.005 k z^{-2}e^{-7j}.
\]
Indeed the first sum is at most $(7+o(1))/\log z$ and the second at most
$(1+o(1))e^{-7j}/(z\log z)$, uniformly in $j$. Since $x_q^2=1$,
$\norm{A_s},\norm{A_r}\le 2^{\pi(z)}\le e^{0.70k}$. With
$d_j=2ke^{-3j}/(3z)$ the moment test in Section~\ref{localfactors}
costs at most $e^{4k/3}$ in coefficient norm. Thus
$0.70+4/3+0.219<2.64$ gives
\[
 \mathcal E[(1+A_r)\ind_{\cB^c}]\ll e^{-0.21k},\qquad
 \mathcal E A_r=1+O(e^{-1.94k})\quad(\mathcal E=\av,\E).
\]

\head{Controlling the polynomial on the exceptional set.}
In Section~\ref{weighted} take $\beta=0$ and $\rho=1/5$. The error on
$\cB$ is at most $e^{-k/2000}$ and
$\norm{\mathcal P}\le e^{(0.42\log5+0.355)k}\le e^{1.031k}$.
The first moment of $A_s\mathcal P$ transfers with error
$O(e^{(0.70+1.031-2.64)k})$. For the second moment we only need
\[
 \av[A_r|\mathcal P|^2]\ll e^{0.082k}
              +e^{(0.70+2\cdot1.031-2.64)k}\ll e^{0.122k}.
\]
The first term is the random bound from Section~\ref{weighted}. The
second comes from \eqref{strong} and the coefficient norm of
$A_r|\mathcal P|^2$. Its growth is harmless since $0.122<0.21$.
Indeed $|A_s|=A_r$, so Cauchy--Schwarz gives
\[
 \av[\ind_{\cB^c}|A_s\mathcal P|]
 \le\big(\av[A_r\ind_{\cB^c}]\,\av[A_r|\mathcal P|^2]\big)^{1/2}
 \ll e^{-0.044k}.
\]
The corresponding random bounds hold for the polynomial and the exact
exponential. Inserting the polynomial on $\cB$, comparing its means,
and removing it on the model side therefore gives
\[
 \av[\ind_{\cB}A_se^{sW}]=\E[A_se^{sW}]+O(e^{-k/2000}).
\]
Take $\cG=\{x\in\cB\}$ and multiply through by
$\E e^{rS_z}\le e^{K(r)}$. Restoring primes above $Y$ costs
$O(|s|^2 e^{K(r)}/Y)$. Applying \eqref{short} on $\cG$ costs
$O(|s|N^{-28}e^{K(r)})$ by the same calculation at real $s=r$.
This proves \eqref{oneMom}.
\newpage
\section{The range and the two tails at one}\label{oneproof}
\head{Proof of Theorem~\ref{oneTH}.}
Let $v^2=K''(r)\sim1/(r\log r)$ as $r\to\infty$.
The tilted sign argument of Section~\ref{local} applies at one. Indeed the
prime block there now has scale $\max(2,r,|t|)$, so for $r\ge2$,
\[
 |\phi_r(t)|\ll
 \begin{cases}
 \exp(-ct^2v^2),& |t|\le r,\\
 \exp(-c|t|/\log(2+|t|)),& |t|>r .
 \end{cases}
\]
For bounded $r$ the same large-$t$ estimate holds. Dyadic summation on
either side of $r$ bounds the third absolute centered moments in total by
$O(\sum_q b_q^3\sech^2(rb_q))\ll1/(r^2\log r)=o(v^3)$.
Consequently the density bound $\|f_r\|_\infty\ll1/v$ and local limit
\eqref{ll} hold, giving
\[
 \Phi_1(\tau)\sim\frac{e^{-I(u)}}{\sqrt{2\pi}\,rv}\quad(\tau\to\infty),
 \qquad \Phi_1(\tau)\asymp\frac{e^{-I(u)}}{1+rv}\quad(\tau\ge2).
\]

\head{The endpoint.}
At $\tau=\log_2 X+\log_3 X-5/2$ we have $r\sim e^{\tau-B_0}$ and
$z\sim(3/16)\log X\log_2 X$. Since $r$ and $I$ increase with $\tau$,
\eqref{oneI} gives, uniformly in \eqref{oneR},
\[
 {\color{blueink}\displaystyle
 \frac rz\le\frac{16}{3}e^{-5/2-B_0}+o(1)
     =0.19305045\ldots+o(1)<0.195,}
 \qquad I(u)\le (0.195+o(1))k .
\]
The second bound uses $I(u)\sim r/\log r$ at the endpoint. Thus
$\Phi_1(\tau)\ge e^{-0.20k}$ for large $X$.
Apply \eqref{oneMom} in the smoothing argument of Section~\ref{end}
with $T=z$. The tilted distribution functions differ by $O(1/(zv))$.
Removing the tilt and restoring the excluded primes gives
\[
 |\Phi_{X,1}(\tau)-\Phi_1(\tau)|
 +|\Psi_{X,1}(\tau)-\Psi_1(\tau)|
 \ll\frac{e^{-I(u)}}{zv}+e^{-0.21k}+X^{-1/2}.
\]
This gives the relative error in \eqref{oneRel} since $1+r\ll e^\tau$.
For $r\to\infty$ the lower-bound argument of Section~\ref{end}
applies with $T=z$. The tilted arithmetic mass of $(u,u+H/r]$
is at least $(rv)^{-1}((H+o(1))/\sqrt{2\pi}-2C_0r/z)$, where
$C_0/(zv)$ bounds the smoothing error. Since $r/z<0.195$ we can
fix $H$ so the parenthesis exceeds one. On this interval the
weight after extracting $e^{-I(u)}$ is at least $e^{-H}$.
For bounded $r$ the relative error tends to zero. This proves the
matching lower bound in \eqref{oneRel}.
Finally $\log\Phi_{X,1}(\tau)=-I(u)+O(\tau)$, and the same holds for
$\log\Psi_{X,1}(\tau)$. Thus \eqref{oneI} proves
\eqref{oneExpansion}.\hfill$\square$

\head{Numerical coefficients.}
Integration by parts gives
$B_j=-\int_0^\infty (\log v)^{j+1}\sech^2v\diff v/(j+1)$.
By the Mellin identity in Section~\ref{series},
\[
 B_j=-\frac1{j+1}\left.\frac{\mathrm d^{j+1}}{\mathrm ds^{j+1}}
 \left(2^{1-s}\Gamma(1+s)(1-2^{1-s})\zeta(s)\right)\right|_{s=0}.
\]
For $j=0$ use $\zeta(0)=-1/2$ and $\zeta'(0)=-\tfrac12\log(2\pi)$ to
obtain $B_0=\gamma+\log(4/\pi)$. Put $a=B_1+B_0^2/2$ and $b=B_2+B_0B_1+B_0^3/6$. Inverting \eqref{oneKP}
gives $\log r=\tau-B_0-a/\tau-(aB_0+b)/\tau^2+O(\tau^{-3})$, whence
\[
 \beta_1=1-a,\qquad \beta_2=2-2a+a^2/2-aB_0-b.
\]
For related expansions in the full discriminant model see \cite{DW,W}.
For prime conductors, the absence of a zero in the local model
permits the sharper coefficient norm in Section~\ref{onemom}.
\newpage

\groupentry{Further consequences}
\section{The difference between the centered tails}\label{asymmetry}
In this section and the next two, fix $1/2<\sigma<1$.
To prove \eqref{catalan} in Theorem~\ref{comparison}, we adapt
\cite[Section~7]{DW} to the full discriminant model in the strip.
Recall that $R=r^{1/\sigma}$, $v^2=K''(r)$ and $G$ is Catalan's constant.

\head{Changing one local factor.}
Start with $S_+$ and replace the value $-a_q$ at $X_q=0$ by $+a_q$ in
increasing order of $q$. Write $V_q$ for the sum with the $q$-term omitted
at that step. Monotone convergence gives exactly
\[
 \Psi(u)-\Phi(u)=\sum_q\frac1{q+1}
                 \PP(u-a_q<V_q\le u+a_q).
\]
Let $M_q=\E e^{rV_q}$ and let $g_q$ be the density of $V_q$ under its
exponential tilt by $r$. The $q$-term on the right is
\[
 \frac{M_q e^{-ru}}{q+1}\int_{-a_q}^{a_q}e^{-rt}g_q(u+t)\diff t.
\]
By \eqref{dprod} the mixed moment before deletion is
$(1+o(1))\E e^{rS_+}$ uniformly in $q$. The deleted factor is at least
$q\cosh(rb_q)/(q+1)$, and removing one prime from the block of
Section~\ref{local} preserves $\|g_q\|_\infty\ll_\sigma1/v$.
By \eqref{ternary} the summand divided by $\Phi(u)$ is
\[
 \ll_\sigma \frac{r a_q e^{r a_q}}{q\cosh(rb_q)}
 \ll_\sigma r q^{-1-2\sigma}e^{-c r/q^\sigma}.
\]

\head{Uniform local limit after deleting a prime.}
Fix $0<\delta<1$. We claim that
\[
 \sup_{\delta R\le q\le R/\delta}\ \sup_{|t|\le a_q}
 \left|v g_q(u+t)-\frac1{\sqrt{2\pi}}\right|=o(1).
\]
Tilting a product measure preserves independence. Thus we may obtain
the tilted $V_q$ by deleting the $q$-term from the tilted mixed sum.
In the indicated range this changes the standardized variable by
$O_{\sigma,\delta}(1/(rv))=o(1)$. By the uniform coupling in
Section~\ref{zeros}, the characteristic functions of $(V_q-u)/v$
therefore converge to $e^{-t^2/2}$ uniformly in $q$ on compact
$t$-intervals. Deleting a prime leaves $\gg Z/\log Z$ primes in
the Fourier block of Section~\ref{local}. The same Gaussian bound
for $|t|\le rv$ and the same $o(1)$ bound for the integral over
$|t|>rv$ give uniform $L^1$ convergence. Inversion and $a_q=o(v)$
prove the claim.

\head{Evaluation.}
In the central range $ra_q=o(1)$ and the omitted local moment is
asymptotic to $\cosh(rb_q)$. Thus the summand divided by $\Phi(u)$
is uniformly asymptotic to
\[
 \frac{2ra_q}{q\cosh(rb_q)}\sim
 \frac{r q^{-1-2\sigma}}{\cosh(rq^{-\sigma})}.
\]
After multiplication by $r\log r$ the preceding majorant contributes
$O_\sigma(\delta^{2\sigma})$ for $q>R/\delta$. For $q<\sqrt R$
it is exponentially small in $\sqrt r$. The intervals
$(2^{-j-1}R,2^{-j}R]$ meeting $[\sqrt R,\delta R)$ contribute
$\ll_\sigma\sum_{2^{-j}<2\delta}2^{2j\sigma}e^{-c2^{j\sigma}}$.
On the central range the prime number theorem and $x=r/q^\sigma$
give the main term
$r^{-1}\int_{\delta^\sigma}^{\delta^{-\sigma}}
 x\,\sech x\,(\log r-\log x)^{-1}\diff x$
before scaling. Let $r\to\infty$ and then $\delta\downarrow0$.
Expanding $\sech x$ and integrating termwise yields
\[
 \lim_{u\to\infty}r\log r\left(\frac{\Psi(u)}{\Phi(u)}-1\right)
 =\int_0^\infty x\,\sech x\diff x=2G .
\]
When $r^2\log r=o(\errscale)$, the relative error in
\eqref{strongrel} is $o(1/(r\log r))$. This proves
\eqref{catalan}.\hfill$\square$
\newpage

\section{Comparing reciprocal thresholds}
To compare the thresholds $e^u$ and $e^{-u}$, put $m=\tfrac12\log\zeta(2\sigma)$.
Then
\[
 \frac{\pr(L(\sigma,\chi)<e^{-u})}{\pr(L(\sigma,\chi)>e^u)}
   =\frac{\Psi_X(u+m)}{\Phi_X(u-m)}.
\]
A bounded shift changes $I(u)$ by $O_\sigma(r(u))$, so each of these two
probabilities has the same expansion \eqref{expansion} at every fixed
logarithmic order. Their ratio detects the shift.

\begin{theorem}\label{skew}
Under GRH, uniformly for $u\to\infty$ in \eqref{extended},
\begin{equation}\label{ratio}
 \log\frac{\Psi_X(u+m)}{\Phi_X(u-m)}\sim-2m\,r(u).
\end{equation}
If also $u=o\big(\xscale\big)$, then
\begin{equation}\label{multiplicative}
 \frac{\Psi_X(u+m)}{\Phi_X(u-m)}
 \sim\exp\left\{-2\sum_{0\le 2j\le d}
      \frac{m^{2j+1}}{(2j+1)!}r^{(2j)}(u)\right\},
 \qquad d=\frac{\sigma}{1-\sigma}.
\end{equation}
The derivatives refer to the exact inverse function $r=(K')^{-1}$.
\end{theorem}
\begin{proof}
Since $I'=r$ and $r(u+t)\sim r(u)$ uniformly for bounded $t$ by
\eqref{rseries}, we have
\[
 I(u+m)-I(u-m)=\int_{-m}^{m}r(u+t)\diff t\sim2m\,r(u).
\]
The error in Section~\ref{end} is $O_\sigma(\log(2+u))=o(r(u))$, giving
\eqref{ratio}. In the smaller range, the prefactors in \eqref{equiv} at $u+m$
and $u-m$ have ratio tending to one by \eqref{der} and \eqref{dprod}, since
$r(u+m)\sim r(u-m)$. The desired ratio is thus
asymptotic to the exponential of the negative integral.

For each fixed $l\ge1$, implicit differentiation gives
$r^{(l)}(u)\ll_{\sigma,l}r(u)/u^l$. Indeed $K''(r)\asymp u/r$ and
$K^{(j+1)}(r)\ll_{\sigma,j}u/r^j$ for $j\ge1$. Upon differentiating
$K'(r(u))=u$ $l\ge2$ times, all terms other than $K''r^{(l)}$ are
$O_{\sigma,l}(u^{1-l})$ by induction. Integrate Taylor's formula up to
the first odd degree at least $\lfloor d\rfloor$. The odd terms cancel.
The next even degree exceeds $d$, so the integrated remainder is $o(1)$
by \eqref{rseries}.
\end{proof}

\head{The transition at $\boldsymbol{\sigma=2/3}$.}
For $\sigma<2/3$ only $2mr$ occurs. From \eqref{der},
$r''=-K'''(r)/K''(r)^3\sim d(d-1)r/u^2$. At $\sigma=2/3$ this grows
like a positive multiple of $(\log u)^2$, so $m^3r''/3$ must already be
retained. For $2/3\le\sigma<4/5$ these two terms suffice. The exponent
in \eqref{multiplicative} requires additive accuracy $o(1)$.
\newpage

\section{Pairing the largest and smallest values by rank}\label{quantile}
Sort the $n$ values of $L(\sigma,\chi)$ in the chosen family as
$0<l_1\le\cdots\le l_n$. For $j/n\to0$ with $j\ge1$, let
$\Phi(u_+)=\Psi(u_-)=j/n$ and suppose the quantiles lie in \eqref{extended}.
With $T\asymp_\sigma\errscale$ as in Section~\ref{complexsec},
\[
 \log l_j=m-u_-+O_\sigma(1/T),\qquad
 \log l_{n+1-j}=m+u_++O_\sigma(1/T).
\]
In the prime family $u_+=u_-$, giving
\[
 l_j l_{n+1-j}=\zeta(2\sigma)(1+O_\sigma(1/T)).
\]
For all fundamental discriminants, with $r=r(u_+)$ and $G$ Catalan's
constant, the more precise formula is
\begin{equation}\label{paired}
 {\color{blueink}\displaystyle
 \log\frac{l_j l_{n+1-j}}{\zeta(2\sigma)}
 =-\frac{2G+o(1)}{r^2\log r}+O_\sigma(1/T).}
\end{equation}
In particular the negative correction is detectable if $r^2\log r=o(T)$.
These statements concern ranks covered by the distribution theorem.
They leave the product of the absolute minimum and maximum open.

\head{Proof.}
By the relative and two-sided estimates in \eqref{strongrel},
for $|t|\le1$ we have
\[
 \left|\log\frac{\Phi_X(u_++t)}{\Phi(u_++t)}\right|
 \ll_\sigma\frac{r(u_+)}{T},\qquad
 \left|\log\frac{\Psi_X(u_-+t)}{\Psi(u_-+t)}\right|
 \ll_\sigma\frac{r(u_-)}{T}.
\]
Section~\ref{end} allows these shifts even at the endpoint.
By the logarithmic derivatives in \eqref{ternary}, taking $t=C/T$ with
$C$ sufficiently large gives
\[
 \Phi_X(u_++t)<j/n<\Phi_X(u_+-t),\qquad
 \Psi_X(u_-+t)<j/n<\Psi_X(u_--t).
\]
This proves the rank estimates even with ties. In the full model Section~\ref{asymmetry} gives
\[
 \log \Psi(u_+)-\log \Psi(u_-)
 =\log\frac{\Psi(u_+)}{\Phi(u_+)}\sim\frac{2G}{r\log r}.
\]
The derivative estimate first gives $0\le u_--u_+\le1$ and then
$u_--u_+\sim2G/(r^2\log r)$. This proves \eqref{paired}.\hfill$\square$

\head{A power of $X$ as rank.}
For $j=\lfloor X^{1-\nu}\rfloor$ with
$0<\nu\le\big((1-\sigma)U_\sigma/H_\sigma^\sigma\big)^{1/(1-\sigma)}$ fixed,
each model quantile has expansion
\[
 u_\pm=\frac{H_\sigma^\sigma\nu^{1-\sigma}}{1-\sigma}\threshold
 \left(1+\frac{-\sigma\log_3 X+\sigma\log(H_\sigma/\nu)+G_1/G_0+\sigma}
                   {\log_2 X}
 +O_{\sigma,\nu}\left(\frac{(\log_3 X)^2}{(\log_2 X)^2}\right)\right).
\]
Indeed $-\log(j/n)=\nu\log X+O(\log_2 X)$. In \eqref{expansion} for the model,
multiply the leading approximation to $u$ above by $1+y/\log_2 X$ with
$y=O(\log_3 X)$. By Section~\ref{series} the coefficient of $1/\log_2 X$ in
both $-\log\Phi(u)/(\nu\log X)$ and $-\log\Psi(u)/(\nu\log X)$ is
\[
 \frac{y+\sigma\log_3 X-\sigma\log(H_\sigma/\nu)-G_1/G_0-\sigma}{1-\sigma}.
\]
Setting it to zero and using monotonicity with the next-order remainder
gives the formula. The model calculation applies also at $\nu=1$, when
$j=1$ and $u_+=u_X$ in Section~\ref{max}. At the stated upper bound on $\nu$,
the negative term $-\sigma\log_3 X$ places both quantiles inside
\eqref{extended} for large $X$, so the arithmetic rank estimates include
equality.
\newpage

\section{Numerical examples}\label{numerics}
Both families have the following values. The count in \eqref{count} uses $c=U_\sigma$.
\begin{center}
\renewcommand{\arraystretch}{1.18}
\begin{tabular}{@{}ccccc@{}}
\hline
$\sigma$ & $H_\sigma$ & Endpoint $U_\sigma$ & Counting exponent & Conjectured $C_\sigma$\\
\hline
$3/5$ &2.870663&\textbf{0.360815}&0.998373 &\textbf{4.706839}\\
$2/3$ &1.905563&\textbf{0.730030}&0.996032 &\textbf{4.611088}\\
$3/4$ &1.438287&\textbf{1.594187}&0.991520 &\textbf{5.253445}\\
$4/5$ &1.287399&\textbf{2.528729}&0.987955 &\textbf{6.119845}\\
$9/10$&1.104773&\textbf{7.434469}&0.978960 &\textbf{10.938199}\\
\hline
\end{tabular}
\end{center}

\head{At $\boldsymbol{\sigma=3/4}$.}
Both $-\log\Phi_X(u)$ and $-\log\Psi_X(u)$ have leading term
$0.08402398757\ldots\,u^4(\log u)^3$. The first relative correction is
\[
 \frac{P_1(\log_2 u)}{\log u}
 =\frac{3\log_2 u-3.409028793\ldots}{\log u}.
\]
Both thresholds
\[
 u=\frac{(\log X)^{1/4}}{(\log_2 X)^{7/8}}
 \qquad\text{and}\qquad
 u=\frac{3(\log X)^{1/4}}{2(\log_2 X)^{3/4}}
\]
exceed the single cutoff scale $(\log X)^{1/4}/\log_2 X$ by a factor tending
to infinity. At the first, \eqref{equiv} gives a relative asymptotic.
At the second, \eqref{expansion} gives the full logarithmic expansion and
\eqref{count} gives the counting exponent $0.993353571\ldots$.

\head{Discrepancy at $\boldsymbol{\sigma=3/4}$ and at one.}
With each family compared to its own model,
Theorem~\ref{cdfthm} with $A=2$ gives
\[
 |\widetilde\Psi_X(x)-\widetilde\Psi(x)|\ll\min(x^2,x^{-2})
 \begin{cases}
   (\log X\log_2 X)^{-3/4}, &\sigma=3/4,\\
   (\log X\log_2 X)^{-1},   &\sigma=1 .
 \end{cases}
\]
For instance, take $h=(\log X)^{-\sigma}$. Then
$h(\log X\log_2 X)^\sigma=(\log_2 X)^\sigma\to\infty$.
On any fixed compact subinterval of $(0,\infty)$, Section~\ref{cdfapps}
gives
\[
 \pr\big(x<L(\sigma,\chi)\le x+(\log X)^{-\sigma}\big)
 =\frac{\widetilde\Psi'(x)}{(\log X)^\sigma}
  \left(1+O\big((\log_2 X)^{-\sigma}\big)\right)
 \qquad\big(\sigma=3/4,\ 1\big).
\]
Here the density is the one for the selected family and $\sigma$.

\head{The level of one expected exceedance.}
Let $N=\log X$, $L=\log_2 X$ and $\ell=\log_3 X$.
Write $n$ for the size of either family, so $\log n=N+O(L)$.
At the conjectured leading level $u_0=C_\sigma N^{1-\sigma}/L^\sigma$,
the model calculation with $\nu=1$ in Section~\ref{quantile} gives
\[
 \frac{u_X}{u_0}=1-\frac{\sigma\ell}{L}+O_\sigma(1/L),\qquad
 \log(n\Phi(u_0))=-\frac{\sigma N\ell}{(1-\sigma)L}+O_\sigma(N/L).
\]
Thus $u_X\sim u_0$ but $n\Phi(u_0)\to0$. If \eqref{expansion} with
$J=1$ held at $u_0$, the same calculation would force a positive
integer count to tend to zero. The leading constant in
Section~\ref{max} therefore cannot serve as a closed endpoint for
that expansion.

For prime conductors at one, put $\tau_0=L+\ell+B_0$.
Equations~\eqref{oneI} and the model tail in Section~\ref{oneproof} give
\[
 -\log\Phi_1(\tau_0)
 =N\left(1-\frac{\ell+B_0-\beta_1}{L}
          +O\left(\frac{\ell^2}{L^2}\right)\right).
\]
Here $n\Phi_1(\tau_0)\to\infty$. Solving $n\Phi_1(\tau)=1$ gives
$\tau=\tau_0+(\ell+B_0-\beta_1)/L+O(\ell^2/L^2)$ by substitution.
This correction is $o(1)$, consistent with the conjecture at one.
\newpage
\begingroup
\small
\phantomsection
\addcontentsline{toc}{section}{\protect\numberline{}References}

\endgroup
\end{document}